\documentclass[11pt]{amsart}
\usepackage{graphicx} 
\usepackage{amsmath, amsthm, amssymb, amsfonts}
\usepackage{amsthm}
\usepackage{hyperref}
\usepackage{enumitem}
\usepackage{geometry}
\usepackage{mathrsfs} 
\usepackage{hyperref} 
\usepackage{amsrefs}
\usepackage{indentfirst}
\usepackage{mathtools}
\usepackage{enumitem}
\usepackage{float}
\usepackage{multirow}
\usepackage{makecell}
\usepackage{xypic}
\usepackage{kotex}
\usepackage{tikz}
\usetikzlibrary{arrows.meta,positioning,calc}
\newcommand{\Eff}{\mathrm{Eff}}

\theoremstyle{definition}
\newtheorem{definition}{Definition}[section]
\newtheorem{proposition}[definition]{Proposition}
\newtheorem{corollary}[definition]{Corollary}

\newtheorem{theorem}[definition]{Theorem}

\newtheorem{lemma}[definition]{Lemma}
\newtheorem{example}[definition]{Example}
\newtheorem{remark}[definition]{Remark}
\newtheorem{condition}[definition]{Condition}
\title{\(\sigma\)-decompositions and restricted base loci of numerical cycle classes}
\author{Ei Thu Thu Kyaw}
\begin{document}
\maketitle

\makeatletter
\begingroup
\renewcommand{\thefootnote}{}
\renewcommand{\@makefntext}[1]{\noindent#1}
\endgroup
\makeatother

\begin{abstract}
We study the $\sigma$-decomposition of pseudoeffective numerical cycle classes on smooth projective varieties. We prove that the positive part of the $\sigma$-decomposition encodes the mobility, and in case of numerical $\mathbb{Q}$-$k$-cycle classes, the Iitaka dimension. We then investigate the behavior of the decomposition under birational morphisms. 
Our main result shows that, over an uncountable algebraically closed field, the support of the negative part coincides with the $k$-dimensional part of the restricted base locus of a pseudoeffective numerical $k$-cycle class. This extends the classical relation between Zariski decomposition and restricted base loci from divisors to numerical cycle classes of arbitrary dimension. We also express the full restricted base locus as the union of the restricted base locus of the positive part and the support of the negative part, answering a question of Lopez. 
\end{abstract}

\section{Introduction}
Throughout this paper, let $X$ be a smooth projective variety of dimension $n$ over an algebraically closed field $K$ of characteristic zero, and let $k$ be an integer with $1\leq k\leq n-1$, unless otherwise stated. 
\vskip 0.05in
O. Zariski (1962) first introduced the notion of the Zariski decomposition of divisors on algebraic surfaces in \cite{Zar62}, and then, many authors subsequently developed the theory of Zariski decomposition in several different directions. (For example, see \cite{Fuj79,Bou04,Nak04}.) For a pseudoeffective divisor $D$ on a smooth projective variety, Nakayama introduced the divisorial Zariski decomposition
$D=P_\sigma(D)+N_\sigma(D)$
using the asymptotic divisorial valuation along prime divisors in \cite{Nak04}. 

\vskip 0.05in
In the same book \cite{Nak04}, Nakayama also observed that a similar construction can be introduced for cycles of arbitrary codimension in the sense that if $\alpha\in N_k(X)$ is a numerical $k$-cycle class and $V$ is an irreducible $k$-dimensional subvariety of $X$, then we may define the asymptotic multiplicity $\sigma_V(\alpha)$ of $\alpha$ along $V$ (see Definition \ref{asymptotic-multiplicity} below), and these asymptotic multiplicities determine the $\sigma$-decomposition of $\alpha$
$$\alpha=P_\sigma(\alpha)+N_\sigma(\alpha),$$
 where $\displaystyle N_\sigma(\alpha)=[\Delta_\sigma(\alpha)]=\sum_{\dim V=k}\sigma_V(\alpha) \cdot [V].$ By construction, the $\sigma$-decomposition is uniquely determined by $\alpha$. If $k=\dim X-1,$ then this coincides with the aforementioned divisorial Zariski decomposition.
\vskip 0.05in
The decomposition of numerical cycle classes has also been
developed from a different point of view by Fulger--Lehmann
\cite{FL17}. Zariski decomposition of a big numerical cycle class in the sense of Fulger--Lehmann is characterized by a movable positive part (see Definition \ref{movable-cone} below for the definition of movable cone) having the same mobility as the given class. On the other hand, the positive part of the $\sigma$-decomposition of a higher codimensional cycle class need not be movable (cf. see \cite[Example 8.2]{FL17}). Thus, the $\sigma$-decomposition and the Zariski decomposition in the sense of \cite{FL17} encode different aspects of the geometry of cycles. A key distinction is that the $\sigma$-decomposition is uniquely determined by the numerical class, whereas the extension of the
Fulger--Lehmann decomposition to arbitrary pseudoeffective classes need not be unique, even for pseudoeffective divisor classes (cf. see \cite[Example~5.14]{FL17}).
\vskip 0.05in

In this paper, we study the $\sigma$-decomposition of pseudoeffective numerical cycle classes and relate their positive and negative parts to asymptotic invariants, birational maps, and numerical base loci. Following \cite{Nak04}, we first give a detailed construction of the $\sigma$-decomposition of the pseudoeffective cycle classes. For a pseudoeffective class $\alpha\in \overline{\mathrm{Eff}}_k(X)$, we define the asymptotic multiplicity $\sigma_V(\alpha)$ of $\alpha$ along $V$ by perturbing $\alpha$ with an ample complete intersection class. In divisorial setting, the positive part of divisorial Zariski decomposition encodes important asymptotic invariants of the original divisor. In particular, it preserves the volume and Iitaka dimension (cf. see \cite[Theorem~5.5]{Bou04} and \cite[Lemma 2.9(1)]{GL13}). We then ask to what extent the positive part $P_\sigma(\alpha)$ retains asymptotic positivity (such as mobility, which is a higher codimensional analogue of volume, or Iitaka dimension) of the class $\alpha$. In fact, one of our results in this paper shows that $P_\sigma(\alpha)$ has the same mobility and Iitaka dimension as $\alpha$.
\begin{theorem}[Theorem \ref{mobility} and Theorem \ref{iitaka dim}]\label{1.1}
Let $\alpha\in\overline{\mathrm{Eff}}_k(X)$. Then
\vskip 0.1in
\begin{enumerate}[label=(\alph*)]
\item $\mathrm{mob}\bigl(P_\sigma(\alpha)\bigr) = \mathrm{mob}(\alpha).$ (Here, $\mathrm{mob}(\alpha)$ denotes the mobility of the numerical cycle class $\alpha$; see Definition \ref{def4.2}.)
\vskip 0.1in
\item If $\alpha \in N_k(X)_{\mathbb{Q}}$ and $N_{\sigma}(\alpha)$ is a numerical $\mathbb{Q}$-$k$-cycle class, then $\kappa(P_{\sigma}(\alpha)) = \kappa(\alpha).$ (Here, $\kappa(\alpha)$ denotes the Iitaka dimension of the numerical cycle class $\alpha$; see Definition \ref{def4.6}.)
\end{enumerate}
\end{theorem}

We next study the behavior of the $\sigma$-decomposition under birational pullbacks in higher codimension. Under the assumption that the pullback of a numerical pseudoeffective class via a birational morphism, is again pseudoeffective, we obtain the following second main result, which is a weaker analogue of Nakayama's pullback inequality for divisors; see \cite[Theorem~III.5.16]{Nak04}, Theorem \ref{nak bir}.

\begin{theorem}[Lemma \ref{exceptional} and Theorem \ref{thm:pullback}]\label{1.3}
Let $\mu \colon Y\to X$ be a birational morphism between smooth projective varieties of dimension $n$. Let $1\leq k\leq n-1$ and let $\alpha\in\overline{\mathrm{Eff}}_k(X)$.
Assume that $\mu^* \alpha \in \overline{\mathrm{Eff}}_k(Y).$ Let $U$ be the largest open subset of $X$ over which $\mu$ is an isomorphism, and let $\mathrm{Exc}(\mu) = Y \setminus \mu^{-1}(U).$ Let $\mu_U \colon \mu^{-1}(U)\rightarrow U$ denote the induced isomorphism.
\vskip 0.1in
\begin{enumerate}[label=(\alph*)]
\item We have
$$\displaystyle \mathrm{Exc}(\mu)=\overline{\bigcup_{\substack{    V\subseteq Y\ \mathrm{irreducible\ closed}\\  \dim V=k,\;\dim\mu(V)<k }}V}^{\,Y},$$ where the Zariski closure is taken in $Y$.

\vskip 0.1in
\item We have
$\Delta_\sigma(\mu^*\alpha)|_{\mu^{-1}(U)}-\mu_U^*\bigl(\Delta_\sigma(\alpha)|_U\bigr)$ is an effective real $k$-cycle on $\mu^{-1}(U)$.
\end{enumerate}
\end{theorem}

Under an additional assumption on $Y$, we obtain the following a slightly stronger result.  
\begin{theorem}[Theorem \ref{global-pullback}] \label{1.3b}
Let $X$ be a smooth projective variety of dimension $n$, let $Z\subseteq X$ be a smooth closed subvariety of codimension $c\geq1$, and let $\mu \colon Y=\mathrm{Bl}_Z X\rightarrow X$ be the blow-up of $X$ along $Z$.
Let $\alpha\in\overline{\mathrm{Eff}}_k(X)$, and assume that $\mu^*\alpha\in\overline{\mathrm{Eff}}_k(Y)$.
Write $N_\sigma(\alpha)=\sum_{i=1}^r a_i \cdot [V_i]$ with $a_i>0.$ Suppose that, for every $1 \leq i \leq r$, either $V_i\cap Z=\varnothing$ or $\dim(V_i\cap Z)\leq k-c.$
Then $$N_\sigma(\mu^*\alpha)-\mu^*N_\sigma(\alpha)\in\overline{\mathrm{Eff}}_k(Y).$$  
\end{theorem}
If $c=1$, then $Z$ is an effective Cartier divisor on $X$, and hence $\mu$ is an isomorphism. Thus the assertion is immediate.

As for the numerical base loci, Lopez introduced numerical stable, augmented, and restricted base loci for cycle classes \cite{Lopez22}.
For a pseudoeffective divisor $D$, the support of $N_\sigma(D)$ coincides with the divisorial part of the restricted base locus $\mathbf B_-(D)$ (see \cite[III.1.4, III.1.9, V.1.3]{Nak04} and \cite[Theorem~4.1]{KL17}). To obtain a similar result in the case of numerical cycle classes, we assume that the base field $K$ is uncountable. Then the following is another main result of this paper.

\begin{theorem}[Theorem \ref{thm6}]\label{1.4}
For any integer  $k$ such that $1 \leq k \leq n-1,$ let $\alpha\in\overline{\mathrm{Eff}}_k(X).$
Then we have $\mathbf B_-^{[k]}(\alpha) = \mathrm{Supp}N_\sigma(\alpha).$
(Here, $\mathbf B_-^{[k]}(\alpha)$ denotes the $k$-dimensional part of the restricted locus of $\alpha$)
\end{theorem}

We may regard Theorem \ref{1.4} as a higher codimensional analogue of the classical divisorial case, that is, for $k=n-1$. As an application, we give an answer to the question posed by Lopez in \cite[Remark 7.6]{Lopez22}, which expresses the restricted base locus of a numerical cycle class in terms of the positive and negative parts of its $\sigma$-decomposition.

\begin{theorem}[Theorem \ref{thm6last}]\label{1.5}
    For every $\alpha\in \overline{\mathrm{Eff}}_k(X),$ we have 
    $\mathbf B_-(\alpha)=\mathbf B_-(P_\sigma(\alpha))\cup \mathrm{Supp}N_\sigma(\alpha).$
\end{theorem}

\vskip 0.1in
This paper is organized as follows.
In Section~2, we provide the basic definitions and preliminary results related to numerical cycle classes, positivity cones, numerical effective systems, and numerical stable base locus.
In Section 3, we recall asymptotic multiplicities and the construction of the
$\sigma$-decomposition for pseudoeffective numerical cycle classes.
In Section 4, we consider some known asymptotic invariants such as mobility and Iitaka dimension under the $\sigma$-decomposition and prove Theorem \ref{1.1}.
In Section~5, we study the birational behavior of asymptotic multiplicities
and negative parts of $\sigma$-decompositions, and prove Theorem \ref{1.3} and Theorem \ref{1.3b}.
Finally, in Section~6, we study the restricted base locus, and prove  Theorem \ref{1.4} and Theorem \ref{1.5}.

\section*{Acknowledgements}
The author thanks her advisor, Prof. Sung Rak Choi, for his many helpful corrections and enlightening discussions. She is also grateful for his constant support and encouragement.

\textbf{AI Disclosure.}
The author used OpenAI’s ChatGPT (GPT-6.3 Astra) to improve the exposition and to assist in checking mathematical arguments. All statements, proofs, and references were independently verified by the author, who takes full responsibility for the manuscript.
\section{Preliminaries}
In this section, we collect definitions and basic results that will be used throughout the paper.
\subsection{Numerical cycle classes and positivity}
For any integer k such that $0\leq k\leq n,$ a real \emph{$k$-cycle} on X is a finite formal linear combination $Z=\sum_{i}a_iV_i$ of closed subvarieties $V_i$ of $X$ where $a_i \in \mathbb{R}$ and $V_i$ is a $k$-dimensional subvariety of $X$ for all $i$. If furthermore, $a_i \in \mathbb{Z}$ for all $i$, then we call $Z$ an integral $k$-cycle. 
We denote the group of integral (resp.\ real) $k$-cycles by $Z_k(X)$ (resp.\ $Z_k(X)_{\mathbb{R}})$.
When $a_i\geq 0$ for all $i$, we say that a real $k$-cycle $Z$ is \emph{effective}. The \emph{support} of a real $k$-cycle $Z$ is the closed subset of $X$ defined as $\mathrm{Supp}(Z)=\bigcup_{a_i\neq0}V_i.$
Following \cite[Example 19.1.5-(a)]{Ful98}, two real $k$-cycles $Z,Z'\in Z_k(X)_\mathbb{R}$ on $X$ are \emph{numerically equivalent}, denoted by $Z\equiv Z'$, if $\deg\bigl(W\cdot (Z-Z')\bigr)=0$ for every $W\in Z_{n-k}(X)_\mathbb{R}$. 
Here the degree map $A_0(X)_{\mathbb R}\to\mathbb R$ denotes the $\mathbb R$-linear extension of the degree homomorphism \cite[Definition~1.4]{Ful98}. Since the base field is algebraically closed, it is given by
$\deg\left(\sum_i a_i[p_i]\right)=\sum_i a_i,$ where the $p_i$ are closed points of $X$.
Following \cite[\S1.3, p.~10]{Ful98}, we denote by
$A_0(X)$ the Chow group of zero-cycles on $X$ modulo rational equivalence, and we let
$A_0(X)_{\mathbb R}:=A_0(X)\otimes_{\mathbb Z}\mathbb R$.

The numerical group $N_k(X)_\mathbb Z$ is defined as
$N_k(X)_{\mathbb Z}= Z_k(X)/\equiv,$ where $\equiv$ is the numerical equivalence relation. Also, let
$$N_k(X)_{\mathbb Q} = N_k(X)_{\mathbb Z}\otimes_{\mathbb Z}\mathbb Q ~~\textrm{and}~~   N_k(X) = N_k(X)_{\mathbb Z}\otimes_{\mathbb Z}\mathbb R.$$ Then $N_k(X)_{\mathbb{Q}}$ (resp.\ $N_k(X)$) is the finite dimensional $\mathbb{Q}$-vector space (resp.\ $\mathbb{R}$-vector space) of rational (resp.\ real) $k$-cycles modulo numerical equivalence. 
If $Z \in Z_k(X)_\mathbb{R}$ is a real $k$-cycle, then its numerical class is denoted by $[Z]\in N_k(X).$ The dual vector space $N_k(X)^{\vee}$ of $N_k(X)$ is called the \emph{space of dual $k$-cycle classes of $X$}, and is denoted by $N^k(X).$ 

Since $X$ is smooth, in view of \cite[Example 15.2.16-(b)]{Ful98}, the natural map $\cdot [X]:N^{n-k}(X)\rightarrow N_k(X)$ defined by $\cdot[X](\xi ) = \xi \cdot [X]$ is an isomorphism so that we may identify $N^{n-k}(X)$ and $N_k(X).$ 

We now recall the definitions of the various cones of numerical cycle classes that are used in this paper.

\begin{definition}\label{def 2A}
    Let $k\geq0$ be an integer.
    \begin{enumerate}[label=(\arabic*)]
    \item The \emph{effective cone} $\mathrm{Eff}_k(X)$ in $N_k(X)$ is the convex cone generated by effective $k$-cycles on $X$. 
    
    \item The \emph{pseudoeffective cone} $\overline{\Eff}_k(X)$ in $N_k(X)$ is the closure of the effective cone $\mathrm{Eff}_k(X)$ of X. 
    
   \item The big cone $\mathrm{Big}_k(X)$ is the interior $\mathrm{Int}(\overline{\mathrm{Eff}}_k(X))$ of $\overline{\Eff}_k(X)$. 
\end{enumerate}
In (2) and (3), the closure and the interior are taken in the usual topology of $N_k(X)$.
\end{definition}
We next define the fundamental cycle of $X$, following \cite[\S1.5, p. 15]{Ful98}.
\begin{definition}
Let $S$ be a pure $d$-dimensional scheme of finite type over base field $K$ with irreducible components $S_1,\ldots,S_r$.
The \emph{fundamental cycle} of $S$ is the effective integral $d$-cycle $[S]:=\sum_{i=1}^r m_iS_i,$ where
$m_i:=\operatorname{length}_{\mathcal O_{S,\eta_i}} (\mathcal O_{S,\eta_i})$
and $\eta_i$ is the generic point of $S_i$. If $S$ is reduced, then $m_i=1$ for every $i$.
\end{definition}
\begin{definition}
[{cf. \cite[Definition 2.12 and Definition 3.1]{FL17}}]\label{movable-cone}\hfill
\begin{enumerate}[label=(\arabic*)]
\item A \emph{family of effective $k$-cycles} on $X$ consists of an integral variety $W$, a reduced closed subscheme $U\subseteq W\times X$ with irreducible components $U_i$ 
and a positive integer multiplicity $a_i$ assigned to each $U_i$, such that each projection $p_i\colon U_i\rightarrow W$ is flat and dominant of relative dimension $k$. The associated effective cycle on $W\times X$ is
$\sum_i a_iU_i$.
Write $p\colon U\rightarrow W,$ and $s\colon U\rightarrow X$ for the two projections. For a closed point $w\in W$, the \emph{cycle-theoretic fiber} over $w$ is $Z_w:=\sum_i a_i Z_{i,w},$ where $Z_{i,w}$ is the fundamental cycle of the scheme-theoretic fiber $(U_i)_w$ of $p_i$ over $w$, viewed as a cycle on $X$.

\item An effective $k$-cycle in $Z_k(X)_\mathbb R$ is called
\emph{strictly movable} if it is a member in such a family for which $s|_{U_i} \colon U_i\to X$ is dominant for every $i$.
The \emph{movable cone} is defined as
$$\mathrm{Mov}_k(X):= \overline{  \mathrm{Cone}\left\{ [Z]\in N_k(X) \;\middle|\; Z \text{ is a strictly movable } k\text{-cycle} \right\}},$$
where the closure is taken in $N_k(X)$.
In particular,
$\mathrm{Mov}_k(X) \subseteq \overline{\mathrm{Eff}}_k(X).$
\end{enumerate}
\end{definition}

\begin{definition}[{cf. \cite[Definition~2.6]{FL17}}]
The \emph{nef cone of codimension-$r$ classes} is the dual cone
\[
\mathrm{Nef}^r(X) := \overline{\mathrm{Eff}}_r(X)^\vee \subseteq N^r(X).
\]
\end{definition}
Thus $\gamma\in N^r(X)$ is nef if $\gamma\cdot\beta\geq0$ for every $\beta\in\overline{\mathrm{Eff}}_r(X).$
When $X$ is smooth, we denote by $\mathrm{Nef}_k(X)\subseteq N_k(X)$ the image of $\mathrm{Nef}^{n-k}(X)$ under the identification $N^{n-k}(X)\cong N_k(X).$

Following \cite[\S 2.1]{FLpos}, let $\mu\colon Y\to X$ be a birational morphism between smooth projective varieties of dimension $n$. As in the statement right above Definition \ref{def 2A}, we may identify $N_k(X) \cong N^{n-k}(X)$ and $N_k(Y) \cong N^{n-k}(Y),$ respectively. Under these identifications, the dual of the pushforward $\mu_* \colon N_{n-k}(Y)\rightarrow N_{n-k}(X)$ allows us to define a pullback map $\mu^* \colon N_{k}(X)\rightarrow N_k(Y),$ as the following composition of three maps: 
$$N_k(X)\cong N^{n-k}(X) \xrightarrow{\;(\mu_*)^\vee\;} N^{n-k}(Y)\cong N_k(Y).$$
We next recall the projection formula, which will be used throughout this paper. For any $\xi\in N^k(X)$ and $\beta \in N_m(Y)$ with $0\leq k\leq m\leq n$, we have
$\mu_*(\mu^*\xi\cdot\beta)=\xi\cdot\mu_*\beta$ in $N_{m-k}(X)$.

\begin{remark}
    The pseudoeffective cone $\overline{\mathrm{Eff}}_k(X)$ is full dimensional and strictly convex in $N_k(X).$ Unlike in the divisor case, birational pullback does not preserve pseudoeffectivity in general (cf. see \cite[\S5.7]{LX16}). Under some additional hypotheses, pseudoeffectivity may be preserved. (For such a case, see \cite[Corollary~6.19]{FL17}.)
\end{remark}

The following example shows that the pullback of a pseudoeffective curve class under a birational morphism between smooth projective varieties need not be pseudoeffective.
\begin{example}\label{pullback pseudoeff eg}
Let $p_1,p_2\in\mathbb P^3$ be two distinct points. Consider the blow-up
$\pi\colon X=\mathrm{Bl}_{p_1,p_2}\mathbb P^3 \rightarrow \mathbb P^3$ at $p_1$ and  $p_2$.
Let $H$ denote the pullback of a hyperplane, and let $E_1$ and $E_2$ be the exceptional divisors over $p_1$ and $p_2$, respectively. 
Let $C\subseteq X$ be the strict transform of the line joining $p_1$ and $p_2$. 
Clearly, $[C]\in\mathrm{Eff}_1(X)\subseteq\overline{\mathrm{Eff}}_1(X).$

Consider the blow-up $\mu\colon Y=\mathrm{Bl}_C X\rightarrow X$ with exceptional divisor $F$. We claim that
$\mu^*[C]\notin\overline{\mathrm{Eff}}_1(Y).$
Indeed, let $D=H-E_1-E_2$. The complete linear system $|D|$ is the pencil of strict transforms of planes containing the line joining $p_1$ and $p_2$. Since two distinct members of this pencil meet transversely along $C$, its base scheme is precisely $C$. 
Thus the linear system $|\mu^*D-F|$ is basepoint free. In particular,
$\mu^*D-F\in\mathrm{Nef}^1(Y).$
On the other hand, since $H\cdot C=1$ and $E_1\cdot C=E_2\cdot C=1,$ we have $D\cdot C=(H-E_1-E_2)\cdot C=-1.$
Since $\mu_*F=0$, the projection formula yields
$$(\mu^*D-F)\cdot\mu^*[C] = \mu_*(\mu^*D-F)\cdot[C] = D\cdot C= -1.$$

Since every pseudoeffective curve class has nonnegative intersection with every nef divisor, it follows that
$\mu^*[C]\notin\overline{\mathrm{Eff}}_1(Y)$.
\end{example}

We next recall the notion of the numerical effective family and its associated numerical base locus, following \cite{Lopez22}.
\begin{definition} [{cf. \cite[Definition 1.1] {Lopez22}}]
For a class $\alpha\in N_k(X),$ we define the numerical effective family $|\alpha|_{\mathrm{num}}$ as $$|\alpha|_{\mathrm{num}} = \left\{ W\in Z_k(X)_{\mathbb R} \;\middle|\; W\geq 0,~ [W]=\alpha \right\}.$$
\end{definition}

If $\alpha\in \mathrm{Big}_k(X),$ then $\alpha$ lies in the effective cone $\mathrm{Eff}_k(X).$ Thus $\alpha$ admits an effective real $k$-cycle representative, and hence, $|\alpha|_{\mathrm{num}}\neq\varnothing.$

\begin{definition}[{cf. \cite[Definition 1.1] {Lopez22}}]
Let $\alpha\in N_k(X)$. The \emph{numerical stable base locus} of $\alpha$ is defined as

$$\mathbf B_{\mathrm{num}}(\alpha) :=
\begin{cases}
X
& \text{if } |\alpha|_{\mathrm{num}}=\varnothing, \\[2mm]
\displaystyle
\bigcap_{Z\in |\alpha|_{\mathrm{num}}}
\mathrm{Supp}(Z)
& \text{if } |\alpha|_{\mathrm{num}}\neq\varnothing.
\end{cases}$$
\end{definition}

\subsection{The divisorial Zariski decomposition}

We briefly recall the construction of divisorial  Zariski decomposition that motivates the extension to cycle-theoretic definition. Let $D$ be a big $\mathbb R$-Cartier
divisor on a smooth projective variety $X$, and let $E$ be a prime
divisor on $X$. The \emph{asymptotic divisorial valuation of $D$ along $E$} is defined as
\[
\sigma_E(D) :=\inf \left\{ \mathrm{mult}_E(D') \;\middle|\; D'\geq0,\ D'\sim_{\mathbb R}D \right\}.
\]
If $D$ is pseudoeffective, we define
\[
\sigma_E(D) := \lim_{\varepsilon\to0^+} \sigma_E(D+\varepsilon A),
\]
where $A$ is an ample divisor. The resulting decomposition
$D=P_\sigma(D)+N_\sigma(D)$ where 
\[
N_\sigma(D)=\sum_{E}\sigma_E(D) \cdot E\qquad\text{and}\qquad P_\sigma(D) = D-N_\sigma(D)
\]
is called the \emph{divisorial Zariski decomposition} or \emph{$\sigma$-decomposition} of $D$ (see \cite[Chapter~III]{Nak04}).

By \cite[Lemma~III.1.5]{Nak04}, for every prime divisor $E$ and every pseudoeffective $\mathbb R$-divisor $D$, the asymptotic divisorial valuation  $\sigma_E(D)$ is finite and the limit is independent of choice of the ample divisor $A$. 

\section{Asymptotic multiplicities and $\sigma$-decomposition
of cycle classes}

In this section, we show that the $\sigma$-decomposition extends to pseudoeffective numerical $k$-cycle classes. We begin by recalling the definition of asymptotic multiplicity and establishing some of its properties. These properties are outlined in \cite[Remark after Corollary III.2.13]{Nak04}, and here, we provide detailed proofs for completeness.

To define the asymptotic multiplicity for a pseudoeffective numerical cycle class, we first verify that the limiting process is well defined and does not depend on the choice of the ample perturbation in the following theorem.
\begin{theorem}\label{Lim}
Let $\alpha\in\overline{\mathrm{Eff}}_k(X)$, and let
$V\subseteq X$ be an irreducible $k$-dimensional subvariety.
For an ample Cartier divisor $H$ on $X$, put
$\omega_H:=[H^{n-k}]\in N_k(X)$. For every $\varepsilon>0$, let
\[
    F_{V,H}(\alpha,\varepsilon) :=
    \inf\left\{
        \mathrm{mult}_V(Z)
        \,\middle|\,
        Z\in|\alpha+\varepsilon \omega_H|_{\mathrm{num}}
    \right\}.
\]
Then the following statements hold.
\begin{enumerate}[label=(\alph*)]
\item The limit $\displaystyle \lim_{\varepsilon\to0^+} F_{V,H}(\alpha,\varepsilon)$
    exists and is a finite nonnegative real number.

\item This limit is independent of the choice of the
    ample Cartier divisor $H$.
\end{enumerate}
\end{theorem}

\begin{proof}
\noindent
\textnormal{(a)}
Since $\omega_H$ is big and $\alpha$ is pseudoeffective, the class $\alpha+\varepsilon\omega_H$ is big for every $\varepsilon>0$. Thus
$|\alpha+\varepsilon\omega_H|_{\mathrm{num}}$ is nonempty, and $F_{V,H}(\alpha,\varepsilon)$ is finite and nonnegative.

Choose a positive integer $d$ such that $dH$ is very ample, and let $H_1,\ldots,H_r\in|dH|$ be general divisors where $r=n-k$. Their intersection defines an effective $k$-cycle having no
irreducible component equal to $V$. Hence $T_H:=\frac{1}{d^r}H_1\cdots H_r$
is an effective real $k$-cycle satisfying $[T_H]=\omega_H,$ and $\mathrm{mult}_V(T_H)=0.$

Let $0<\varepsilon_1<\varepsilon_2$.
For every
$Z\in|\alpha+\varepsilon_1\omega_H|_{\mathrm{num}}$,
the cycle $Z+(\varepsilon_2-\varepsilon_1)T_H$ is an effective representative of
$\alpha+\varepsilon_2\omega_H$, and
$\mathrm{mult}_V \bigl(Z+(\varepsilon_2-\varepsilon_1)T_H\bigr) =\mathrm{mult}_V(Z).$
Taking the infimum over all such $Z$ gives
\[
    F_{V,H}(\alpha,\varepsilon_2) \leq F_{V,H}(\alpha,\varepsilon_1).
\]
Therefore $F_{V,H}(\alpha,\varepsilon)$ is nondecreasing as $\varepsilon$ decreases to zero, and hence, the limit exists in $[0,+\infty]$.

To prove finiteness, let $Z\in|\alpha+\varepsilon \omega_H|_{\mathrm{num}}$ and write $ Z=aV+Z',$ where  $a=\mathrm{mult}_V(Z)$ and $Z'\geq0.$
Since $H$ is ample, $H^k\cdot[Z']\geq0,$ and $H^k\cdot[V]>0.$
Consequently,

$$\begin{aligned}
    H^k\cdot\alpha+\varepsilon H^n
    &= H^k\cdot[Z]
    &= a\bigl(H^k\cdot[V]\bigr)+H^k\cdot[Z']
    &\geq  a\bigl(H^k\cdot[V]\bigr).
\end{aligned}$$

For $0<\varepsilon\leq1$,  it follows that
$$\begin{aligned}
      0\leq F_{V,H}(\alpha,\varepsilon)
      &\leq \frac{H^k\cdot\alpha+\varepsilon H^n}
         {H^k\cdot[V]}
      &\leq \frac{H^k\cdot\alpha+H^n} {H^k\cdot[V]},
\end{aligned}$$
and hence we obtain  $\displaystyle \lim_{\varepsilon\to0^+} F_{V,H}(\alpha,\varepsilon)<+\infty$.

\medskip
\noindent
\textnormal{(b)}
Let $A$ be an ample divisor, and let $\omega_A=[A^r]$ with $r=n-k$.
Choose a positive integer $m$ sufficiently large that
$mH-A$ is ample. Then
\[
    m^r\omega_H= m^r [H^r]= \omega_A+
    \sum_{j=0}^{r-1} \binom{r}{j}[A^j(mH-A)^{r-j}],
\]
where $\eta= \sum_{j=0}^{r-1} \binom{r}{j}[A^j(mH-A)^{r-j}]$.

We claim that $\eta$ has an effective real representative
$T_\eta$ satisfying $\mathrm{mult}_V(T_\eta)=0$.
Choose a positive integer $d$ such that both $dA$ and $d(mH-A)$ are very ample. Since the linear systems $|dA|$ and $|d(mH-A)|$ are basepoint free, the divisors may be chosen generally so that their intersection is proper and does not contain $V$ as an irreducible component.
Thus the cycle $T_\eta:= \sum_{j=0}^{r-1}\binom{r}{j}T_j$ is effective and satisfies  $[T_\eta]=\eta, ~\mathrm{mult}_V(T_\eta)=0,$ where $[T_j]=[A^j(mH-A)^{r-j}]$

For every $\varepsilon>0$ and every
$Z\in|\alpha+\varepsilon \omega_A|_{\mathrm{num}}$,
the cycle $Z+\varepsilon T_\eta$ is effective and satisfies
\[
    [Z+\varepsilon T_\eta]= \alpha+\varepsilon \omega_A+\varepsilon\cdot \eta=\alpha+m^r\varepsilon \omega_H.
\]
Moreover, $\mathrm{mult}_V(Z+\varepsilon T_\eta) = \mathrm{mult}_V(Z).$
Taking the infimum over all such $Z$ yields
\[
    F_{V,H}(\alpha,m^r\varepsilon)
    \leq
    F_{V,A}(\alpha,\varepsilon).
\]
By part~\textnormal{(a)}, both limits exist and are finite.
By letting $\varepsilon\to0^+$, we obtain
$$\lim_{t\to0^+}F_{V,H}(\alpha,t)\leq \lim_{\varepsilon\to0^+}F_{V,A}(\alpha,\varepsilon).$$

Interchanging the roles of $H$ and $A$, choose a positive integer $q$ such that $qA-H$ is ample and repeat the same argument. This gives the reverse inequality. Hence
$$\lim_{\varepsilon\to0^+}F_{V,H}(\alpha,\varepsilon) = \lim_{\varepsilon\to0^+}F_{V,A}(\alpha,\varepsilon),$$
which proves independence of $H$.
\end{proof}

This leads to the following definition.

\begin{definition} 
[{cf. \cite[Remark after Corollary III.2.13]{Nak04}}] \label{asymptotic-multiplicity}
Let $\alpha\in\overline{\mathrm{Eff}}_k(X)$, and let $V$ be an irreducible $k$-dimensional subvariety of $X$.
Fix an ample Cartier divisor $H$ on $X$ and let $\omega_H =[H^{n-k}]\in N_k(X)$.
The asymptotic multiplicity of $\alpha$ along $V$ is
defined as
$$\sigma_V(\alpha) :=\lim_{\varepsilon\to0^+} \inf\left\{ \mathrm{mult}_V(Z) \,\middle|\, Z\in|\alpha+\varepsilon \omega_H|_{\mathrm{num}}\right\},$$
where $\mathrm{mult}_V(Z)$ denotes the coefficient of $V$ in the effective real $k$-cycle $Z$, taken to be zero when $V$ is not a component of $Z$.
\end{definition}

The following lemma shows the subadditivity and positive homogeneity of asymptotic multiplicities on the pseudoeffective cone.
\begin{lemma}
Let $\alpha,\beta\in\overline{\mathrm{Eff}}_k(X)$, and let $V$ be an irreducible $k$-dimensional subvariety of $X$. Then
\vskip 0.1in
\begin{enumerate}[label=(\alph*)]
\item \emph{(Subadditivity)} $\sigma_V(\alpha+\beta) \leq \sigma_V(\alpha)+\sigma_V(\beta)$
and
\vskip 0.1in
\item \emph{(Homogeneity)} $\sigma_V(t\alpha)=t\,\sigma_V(\alpha),$ for any $t>0$.
\end{enumerate}
\end{lemma}

\begin{proof}
Fix an ample Cartier divisor $H$ on $X$ and let
$\omega_H:=[H^{n-k}]\in N_k(X)$.
Using the same notation with Theorem~\ref{Lim}, we have
\[
    \sigma_V(\gamma) =\lim_{\varepsilon\to0^+} F_{V,H}(\gamma,\varepsilon),~
    \text{for every }
    \gamma\in\overline{\mathrm{Eff}}_k(X).
\]

\medskip
\noindent
\textnormal{(a)}
Fix $\varepsilon>0$.
For any effective real cycles
$Z_1\in|\alpha+\varepsilon\omega_H|_{\mathrm{num}}$ and 
$Z_2\in|\beta+\varepsilon \omega_H|_{\mathrm{num}},$ we have
$$Z_1+Z_2 \in |\alpha+\beta+2\varepsilon \omega_H|_{\mathrm{num}}.$$
Hence
\[
    F_{V,H}(\alpha+\beta,2\varepsilon)\leq \mathrm{mult}_V(Z_1+Z_2)= \mathrm{mult}_V(Z_1)+\mathrm{mult}_V(Z_2).
\]
Taking the infimum independently over $Z_1$ and $Z_2$
gives
\[
    F_{V,H}(\alpha+\beta,2\varepsilon)\leq  F_{V,H}(\alpha,\varepsilon)   +  F_{V,H}(\beta,\varepsilon).
\]
By Theorem~\ref{Lim}, the limits exist and are finite. Let $\varepsilon\to0^+$, so that
$2\varepsilon\to0^+$, then we obtain
$\sigma_V(\alpha+\beta)\leq\sigma_V(\alpha)+\sigma_V(\beta).$

\medskip
\noindent
\textnormal{(b)}
Fix $t>0$.
For every $\varepsilon>0$, the map
$\left|\alpha+\frac{\varepsilon}{t}\omega_H \right|_{\mathrm{num}} \rightarrow |t\alpha+\varepsilon \omega_H|_{\mathrm{num}}$
given by $Z\mapsto tZ,$ is a bijection whose inverse is multiplication by $t^{-1}$.
Since multiplicity $\mathrm{mult}$ satisfies homogeneity, taking infima for both sides yields
$F_{V,H}(t\alpha,\varepsilon) =t\,F_{V,H}\left(\alpha,\frac{\varepsilon}{t}\right).$
Consequently,
$\sigma_V(t\alpha)=\lim_{\varepsilon\to0^+} F_{V,H}(t\alpha,\varepsilon)=t\lim_{\varepsilon\to0^+}  F_{V,H}\left(\alpha,\frac{\varepsilon}{t}\right)=t\,\sigma_V(\alpha),$
as required.
\end{proof}

\begin{lemma}
[{cf. \cite[Remark after Corollary III.2.13]{Nak04}}]\label{continuity}
Let $X$ be a smooth projective variety of dimension $n$, and let $W$ be an irreducible $k$-dimensional subvariety of $X$. Then the following statements hold.
\vskip 0.1in
\begin{enumerate}[label=(\alph*)]
\item The function $\sigma_W \colon \overline{\mathrm{Eff}}_k(X)  \rightarrow \mathbb{R}_{\geq 0}$
    is lower semicontinuous with respect to the topology induced by the real vector space $N_k(X)$.
\vskip 0.1in
\item For any
    $\alpha,\eta \in \overline{\mathrm{Eff}}_k(X)$, we have
 $\displaystyle \lim_{t \to 0^+}\sigma_W(\alpha+t\eta) =  \sigma_W(\alpha).$
\end{enumerate}
\end{lemma}

\begin{proof}
Fix an ample Cartier divisor $H$ on $X$ and let
$\omega_H=[H^{n-k}]\in N_k(X)$.
We first show that $\sigma_W$ is continuous on
$\mathrm{Big}_k(X).$
For notational convenience, we write
$$s_W(\beta):=\inf\left\{\mathrm{mult}_W(Z) \,\middle|\, Z\in|\beta|_{\mathrm{num}} \right\},~ \text{for every}~\beta\in\mathrm{Big}_k(X).$$
Since every big class admits an effective real representative, we have $s_W$ is finite and nonnegative.
For $\beta_1,\beta_2\in\mathrm{Big}_k(X)$ and $0<\lambda<1$, taking convex combinations of effective representatives, and then, taking infima gives
$$s_W\bigl(\lambda\beta_1+(1-\lambda)\beta_2\bigr)\leq\lambda s_W(\beta_1)+(1-\lambda)s_W(\beta_2).$$
Thus $s_W$ is a convex function on the open convex cone $\mathrm{Big}_k(X)$. Since $N_k(X)$ is finite-dimensional, $s_W$ is continuous on $\mathrm{Big}_k(X)$. Consequently, by the definition of $\sigma_W$, we have
$$\sigma_W(\beta)    =  \lim_{\delta\to0^+}s_W(\beta+\delta \omega_H) = s_W(\beta),~
\text{for every }\beta\in\mathrm{Big}_k(X).$$
In particular, $\sigma_W$ is continuous on $\mathrm{Big}_k(X).$ 

Now, for every $\gamma\in\overline{\mathrm{Eff}}_k(X)$
and $\varepsilon>0$, the class
$\gamma+\varepsilon\omega_H$ is big.
Hence, we obtain 
$$\lim_{\varepsilon\to0^+} \sigma_W(\gamma+\varepsilon \omega_H)  = \lim_{\varepsilon\to0^+} s_W(\gamma+\varepsilon\omega_H)= \sigma_W(\gamma).$$
\medskip
\noindent
\textnormal{(a)}
As in the proof of Theorem~\ref{Lim}, a suitable general complete intersection of sufficiently large multiples of $H$ gives an effective real $k$-cycle $T_H$ such that
$[T_H]=\omega_H, \text{with~}\mathrm{mult}_W(T_H)=0.$
Thus $s_W(\omega_H)=0$, and hence, $\sigma_W(\omega_H)=0$.
By subadditivity and homogeneity, for every $\gamma\in\overline{\mathrm{Eff}}_k(X)$ and $\varepsilon>0$, we have
$\sigma_W(\gamma+\varepsilon\omega_H)\leq \sigma_W(\gamma)+\varepsilon\sigma_W(\omega_H) =\sigma_W(\gamma).$

Let $\{\alpha_j\}_{j\geq1}$ be a sequence in $\overline{\mathrm{Eff}}_k(X)$ converging to $\alpha\in\overline{\mathrm{Eff}}_k(X)$.
For each fixed $\varepsilon>0$, continuity on the big cone and the above inequality give
$$\sigma_W(\alpha+\varepsilon \omega_H)=\lim_{j\to\infty} \sigma_W(\alpha_j+\varepsilon \omega_H)\leq \liminf_{j\to\infty}\sigma_W(\alpha_j).$$
By letting $\varepsilon\to0^+$, we obtain $\sigma_W(\alpha)\leq \displaystyle \liminf_{j\to\infty}\sigma_W(\alpha_j).$
This proves lower semicontinuity on the pseudoeffective cone.

\medskip
\noindent
\textnormal{(b)}
Let $\alpha,\eta\in\overline{\mathrm{Eff}}_k(X)$. Since $\alpha+t\eta$ converges to $\alpha$ in $N_k(X)$ as $t\to0^+$, part~\textnormal{(a)} gives
$$\sigma_W(\alpha)\leq \liminf_{t\to0^+}\sigma_W(\alpha+t\eta).$$

On the other hand, subadditivity and homogeneity
yield
$$\sigma_W(\alpha+t\eta)\leq \sigma_W(\alpha)+t\sigma_W(\eta),~  \text{for every }t>0.$$
Since $\sigma_W(\eta)$ is finite, it follows that $\displaystyle \limsup_{t\to0^+}\sigma_W(\alpha+t\eta)  \leq  \sigma_W(\alpha).$
Combining above inequalities proves the desired limit.
\end{proof}

Now, we observe a useful property for asymptotic multiplicities. We then conclude that, for every pseudoeffective class $\alpha$, only finitely many irreducible $k$-dimensional subvarieties $V$ of $X$ satisfy $\sigma_V(\alpha)>0$. This allows us to define the negative part $N_\sigma(\alpha)$ and hence the $\sigma$-decomposition. 

The following proposition extends the divisor case treated in \cite[Lemma~III.1.8]{Nak04} to arbitrary cycle classes.

\begin{proposition} \label{prop3.5}
Let $\alpha \in \overline{\mathrm{Eff}}_k(X),$ and let $V_1,\ldots,V_r \subset X$ be mutually distinct irreducible $k$-dimensional subvarieties. Suppose that $0 \leq s_i \leq \sigma_{V_i}(\alpha) ~ \text{for } i=1,\ldots,r.$
Let $\Delta = \sum_{i=1}^r s_i V_i.$ Then we have $\alpha-[\Delta] \in \overline{\mathrm{Eff}}_k(X).$
\end{proposition}

\begin{proof}
We divide the proof into three steps.

\noindent
\textbf{Step 1.}
Assume first that $\alpha\in\mathrm{Big}_k(X)$ and that $s_i<\sigma_{V_i}(\alpha)$ whenever $s_i>0$.

Choose $0<\lambda<1$ sufficiently close to $1$ so that $\frac{s_i}{\lambda}\leq \sigma_{V_i}(\alpha)$ for every $i$.
For any $Z\in|\alpha|_{\mathrm{num}}$, we have $$\mathrm{mult}_{V_i}(Z)\geq \sigma_{V_i}(\alpha) \geq \frac{s_i}{\lambda}.$$
Hence $Z-\frac{1}{\lambda}\Delta\geq0,$
and therefore $\alpha-\frac{1}{\lambda}[\Delta]\in\overline{\mathrm{Eff}}_k(X).$ Since
$$ \alpha-[\Delta] = (1-\lambda)\alpha + \lambda\left( \alpha-\frac{1}{\lambda}[\Delta]\right), $$
the first term is big and the second is pseudoeffective. Thus $\beta:=\alpha-[\Delta] $ is big.

\noindent
\textbf{Step 2.}
Suppose now that
$\alpha\in\overline{\mathrm{Eff}}_k(X)$ and that $s_i<\sigma_{V_i}(\alpha)$ whenever $s_i>0$.

Fix an ample divisor $H$ and set $\omega_H:=H^{n-k}.$
By the definition of asymptotic multiplicity for pseudoeffective classes,
$\sigma_{V_i}(\alpha+\varepsilon \omega_H) \rightarrow \sigma_{V_i}(\alpha)$ as $\varepsilon\to0^+.$
Hence, for all sufficiently small $\varepsilon>0$, $s_i< \sigma_{V_i}(\alpha+\varepsilon \omega_H)$ whenever $s_i>0$. Since $\alpha+\varepsilon \omega_H$ is big, Step~1 gives
$\alpha+\varepsilon \omega_H-[\Delta] \in\mathrm{Big}_k(X).$
Set $\beta:=\alpha-[\Delta]$. Then
$\beta+\varepsilon \omega_H=\alpha+\varepsilon \omega_H-[\Delta].$
Since $\beta+\varepsilon \omega_H$ is pseudoeffective for arbitrarily small $\varepsilon>0$, the closedness of the pseudoeffective cone gives $\beta\in\overline{\mathrm{Eff}}_k(X).$

\noindent
\textbf{Step 3.}
Suppose now that $0\leq s_i\leq \sigma_{V_i}(\alpha)$. 

For $0<\lambda<1$, set $\Delta_\lambda:=\lambda\Delta,$ and $\beta_\lambda:=\alpha-[\Delta_\lambda].$
Then $\lambda s_i<\sigma_{V_i}(\alpha)$ whenever $s_i>0$. By Step~2, we have $\beta_\lambda\in\overline{\mathrm{Eff}}_k(X)$.
As $\lambda\to1^-$, we have $\beta_\lambda\rightarrow \beta:=\alpha-[\Delta].$
Since the pseudoeffective cone is closed,
$\beta\in\overline{\mathrm{Eff}}_k(X).$
This proves the statement.
\end{proof}

As a direct consequence, we obtain the following two important corollaries.

\begin{corollary}\label{Cor3a}
    Under the assumptions and notation of Proposition 3.5, for every irreducible k-dimensional subvariety $W$ of $X$, we have $\sigma_W(\alpha-[\Delta])= \sigma_W(\alpha) - \mathrm{mult}_W(\Delta).$
\end{corollary}
\begin{proof}
    Let $\Delta=\sum _{i=1}^r s_i\cdot V_i$ and fix $0<t<1$. 
Since $ts_i\leq \sigma_{V_i}(\alpha)$ whenever $s_i>0$, we have $ts_i\leq
\sigma_{V_i}(\alpha+\varepsilon\omega_H)$ for all i and all sufficiently small $\varepsilon>0$.
Since $\alpha+\varepsilon\omega_H$ is big, every $Z\in|\alpha+\varepsilon\omega_H|_{\mathrm{num}}$ satisfies 
$\mathrm{mult}_{V_i}(Z)\geq\sigma_{V_i}(\alpha+\varepsilon\omega_H)\geq ts_i.$
Hence, $Z-t\Delta$ is effective and has numerical class $\alpha-t[\Delta]+\varepsilon\omega_H$. Therefore, we obtain a bijection $\phi$
between $|\alpha+\varepsilon\omega_H|_{\mathrm{num}}$ and $|\alpha-t[\Delta]+\varepsilon\omega_H|_{\mathrm{num}}$ given by $\phi(Z)= Z-t\Delta$ whose inverse is given by $\phi^{-1}(W)= W+t\Delta$.

Consequently, for every irreducible $k$-dimensional subvariety $V\subseteq X$, we have
$F_{V,H}(\alpha-t[\Delta],\varepsilon)=F_{V,H}(\alpha,\varepsilon)-t \mathrm{mult}_V(\Delta).$
Letting $\varepsilon\to0^+$ gives
$\sigma_V(\alpha-t[\Delta]) = \sigma_V(\alpha)-t\,\mathrm{mult}_V(\Delta).$
Finally, let $\beta=\alpha-[\Delta]$, which is pseudoeffective by Proposition \ref{prop3.5}. Since
$\alpha-t[\Delta] =\beta+(1-t)[\Delta],$ Lemma \ref{continuity}-(b) allows us to let $t\to1^-$,
we conclude that
$\sigma_V(\alpha-[\Delta]) =\sigma_V(\alpha)-\mathrm{mult}_V(\Delta).$
\end{proof}
\begin{corollary}
\label{cor:linear-independence}
Let $\alpha\in \overline{\mathrm{Eff}}_k(X),$ and let $V_1,\ldots,V_r$ be mutually distinct irreducible $k$-dimensional subvarieties of $X$ such that 
$\sigma_{V_i}(\alpha)>0, ~\text{for every } i.$
Then the numerical classes $[V_1],\ldots,[V_r]$ in $N_k(X)$ are linearly independent.
\end{corollary}

\begin{proof}
Suppose to the contrary that there exists $a_i$ nonzero for some $i$ such that $\sum_{i=1}^r a_i[V_i]=0.$
Since every nonzero effective $k$-cycle has positive intersection with $k$-th power of an ample divisor, the coefficients $a_i$ cannot have the same sign for all $i$. Indeed, intersecting with $H^k$ would otherwise give a
strictly positive (or strictly negative) number, contradicting
numerical triviality.

Set $I_+:=\{i\in \{1,\ldots,r\}\mid a_i>0\},$ and $I_-:=\{i\in \{1,\ldots,r\}\mid a_i<0\}.$
Choose $t>0$ sufficiently small so that $t|a_i| \leq \sigma_{V_i}(\alpha)$ for every $i$.
Define
\[
\Delta_+:= t\sum_{i\in I_+} a_iV_i,
\qquad \Delta_- := t\sum_{i\in I_-}(-a_i)V_i.
\]
By assumption, we have $[\Delta_+]=[\Delta_-].$
Hence $\beta:=\alpha-[\Delta_+]=\alpha-[\Delta_-]$
as numerical classes.

Fix $i\in I_+$. By Corollary~\ref{Cor3a}, we observe that  $\sigma_{V_i}(\beta) = \sigma_{V_i}(\alpha)-ta_i$ when $\beta$ is represented as $\alpha-[\Delta_+].$ On the other hand, $V_i$ is not a component of $\Delta_-$, and hence Corollary~\ref{Cor3a} gives
$$\sigma_{V_i}(\beta) = \sigma_{V_i}(\alpha)$$ when $\beta$ is represented as $\alpha-[\Delta_-].$
Therefore $ta_i=0,$ which contradicts $t>0$ and $a_i>0$.
Thus $[V_1],\ldots,[V_r]$ are linearly independent.
\end{proof}
Since $N_k(X)$ is finite dimensional, above corollary gives the following result.

\begin{corollary} \label{cor:finiteness-negative-support}
Let $\alpha\in \overline{\mathrm{Eff}}_k(X).$
Then $\sigma_V(\alpha)>0$ for only finitely many irreducible $k$-dimensional subvarieties $V\subset X$.
More precisely,
\[\#\left\{ V\subset X \ \middle|\ V~ \text{is irreducible},~ \dim V=k,\; \sigma_V(\alpha)>0 \right\} \leq \dim_{\mathbb R}N_k(X). \]
\end{corollary}

\begin{proof}
Let $V_1,\ldots,V_r$ be mutually distinct irreducible $k$-dimensional subvarieties satisfying $\sigma_{V_i}(\alpha)>0.$
By Corollary~\ref{cor:linear-independence}, the classes $[V_1],\ldots,[V_r]$ are linearly independent in the finite-dimensional real vector space
$N_k(X)$. Hence $$r\leq \dim_{\mathbb R}N_k(X).$$
This proves the assertion.
\end{proof}

By Corollary~\ref{cor:finiteness-negative-support}, there are only finitely many irreducible \(k\)-dimensional subvarieties $V$ of $X$ such that $\sigma_V(\alpha)>0$. This result allows us to define the $\sigma$-decomposition of a pseudoeffective \(k\)-cycle class as follows.

\begin{definition}
\label{def:sigma-decomposition-psef}
For $\alpha\in \overline{\mathrm{Eff}}_k(X),$ let
$\displaystyle \Delta_\sigma(\alpha) = \sum_{\dim V=k} \sigma_V(\alpha)\cdot V\in Z_k(X)_\mathbb R,$ and let $N_\sigma(\alpha)=[\Delta_\sigma(\alpha)]$ and $P_\sigma(\alpha) = \alpha-N_\sigma(\alpha).$ Then the expression 
$$\alpha = P_\sigma(\alpha) + N_\sigma(\alpha)$$ 
is called the \emph{$\sigma$-decomposition of $\alpha$}. We call $P_\sigma(\alpha)$ the \emph{positive part} and $N_\sigma(\alpha)$ the \emph{negative part} of $\alpha$.
\end{definition}
We use the notation
$\mathrm{Supp}N_\sigma(\alpha):=\mathrm{Supp}\Delta_\sigma(\alpha)=
\bigcup_{\sigma_V(\alpha)>0}V.$

\begin{remark}
For any $\Delta_\sigma(\alpha)=\sum_{i=1}^r \sigma_{V_i}(\alpha) \cdot V_i\in Z_k(X)_\mathbb R,$
Proposition \ref{prop3.5} gives
$P_\sigma(\alpha)=\alpha-[\Delta_\sigma(\alpha)]\in\overline{\mathrm{Eff}}_k(X).$
Moreover, for every irreducible $k$-dimensional subvariety $W\subseteq X$, Corollary \ref{Cor3a} yields
$\sigma_W\bigl(P_\sigma(\alpha)\bigr) =\sigma_W(\alpha)-\mathrm{mult}_W\Delta_\sigma(\alpha)   =0.$
\end{remark}

\section{Mobility and Iitaka dimension}
Throughout this section, let $X$ be a smooth projective variety of dimension $n$. We study the behavior of the mobility and the Iitaka dimension under the $\sigma$-decomposition of a pseudoeffective numerical cycle class. More precisely, we compare the mobility and the Iitaka dimension of a class $\alpha$ with those of its positive part $P_\sigma(\alpha)$.
\subsection{Mobility under the $\sigma$-decomposition}

We first recall the notion of mobility and the Zariski decomposition for numerical cycle classes introduced in \cite{FL17}.
\begin{definition} [{cf. \cite[Definition~4.2]{FL17}}]
Let $p$ be a family of effective $k$-cycles on $X$ with numerical class $[p]=\alpha$.
The \emph{mobility count} of $p$ is the largest integer $m$ such that for every $m$ general points of $X$, there exists a cycle $Z$ in the family $p$ containing them. The \emph{mobility count} of a class $\alpha$ is the largest mobility count among all families $p$. We denote it by $\mathrm{mc}(\alpha)$.
\end{definition}

\begin{definition}[{cf. \cite[Definition 4.1]{FL17}}] \label{def4.2}
Let $\alpha\in N_k(X)_\mathbb{Z}$. The \emph{mobility} of $\alpha$ is defined as
$$\mathrm{mob}(\alpha) := \limsup_{m\to\infty} \frac{\mathrm{mc}(m\alpha)} {m^{\frac{n}{n-k}}/n!}.$$
\end{definition}
By \cite[Theorem~4.3]{FL17}, the mobility function extends continuously to
$\mathrm{mob}\colon N_k(X)\to \mathbb R,$
and
$\mathrm{mob}(\alpha)>0$ if and only if $\alpha\in \mathrm{Big}_k(X).$
In particular, if $\alpha$ is pseudoeffective but not big, then $\mathrm{mob}(\alpha)=0.$

In the divisorial case ($k=n-1$), the mobility function coincides with the volume function; see \cite[Example 5.4]{Leh16}.
\begin{definition}[{cf. \cite[Definition 5.1]{FL17}}]\label{decomposition}
Let $X$ be a projective variety and let $\alpha\in N_k(X)$ be a big class. A \emph{mobility-Zariski decomposition} of $\alpha$ is the expression $$\alpha=P(\alpha)+N(\alpha)$$ such that $P(\alpha)\in\mathrm{Mov}_k(X), N(\alpha)\in \mathrm{Eff}_k(X)$, and $\mathrm{mob}(P(\alpha))=\mathrm{mob}(\alpha).$ 
\end{definition}

\begin{remark}
By \cite[Theorem 1.6]{FL17}, every pseudoeffective cycle class admits a mobility-Zariski decomposition. Such a decomposition, however, need not be unique. 
For instance, if $X$ is the blow-up of $\mathbb P^2$ at nine very general points, then the anticanonical class $[-K_X]$ admits infinitely many such decompositions; see \cite[Example 5.14]{FL17}.
\end{remark}

To introduce the next lemma, we define $\gamma_1\preceq \gamma_2$ if $\gamma_2-\gamma_1\in \overline{\mathrm{Eff}}_k(X),$ for $\gamma_1,\gamma_2\in N_k(X)$.

\begin{lemma}[{cf. \cite[Proposition 8.1]{FL17}}]\label{comparison}
For $\alpha\in \mathrm{Big}_k(X),$ let $\alpha=P+N$ be a mobility-Zariski decomposition. Then $N_\sigma(\alpha)\preceq N.$
\end{lemma}

The following consequence of the comparison with the mobility-Zariski decomposition in \cite{FL17} extends the corresponding mobility preservation from the big cone to the pseudoeffective cone.

\begin{theorem}\label{mobility}
    Let $\alpha \in \overline{\mathrm{Eff}}_k(X).$ Then $\mathrm{mob}\bigl(P_\sigma(\alpha)\bigr)= \mathrm{mob}(\alpha).$
\end{theorem}
\begin{proof}
Suppose first that $\alpha$ is big.
Let $\alpha=P(\alpha)+N(\alpha)$ be a mobility-Zariski decomposition in the sense of Definition \ref{decomposition}. Then $\mathrm{mob}(P(\alpha))=\mathrm{mob}(\alpha).$ By Lemma \ref{comparison}, we have $N_\sigma(\alpha) \preceq N(\alpha).$
Hence $N(\alpha)-N_\sigma(\alpha) \in \overline{\mathrm{Eff}}_k(X).$ Comparing the two decompositions of $\alpha$, we obtain $$P_\sigma(\alpha)=\alpha-N_\sigma(\alpha)=P(\alpha)+\bigl(N(\alpha)-N_\sigma(\alpha)\bigr).$$
By monotonicity of mobility, $\mathrm{mob}\bigl(P_\sigma(\alpha)\bigr)\geq \mathrm{mob}\bigl(P(\alpha)\bigr)=\mathrm{mob}(\alpha).$ On the other hand, $\alpha=P_\sigma(\alpha)+N_\sigma(\alpha),$ where $N_\sigma(\alpha)\in \overline{\mathrm{Eff}}_k(X).$ Thus, we have $\mathrm{mob}(\alpha)\geq \mathrm{mob}\bigl(P_\sigma(\alpha)\bigr).$

Now, suppose that $\alpha$ is a pseudoeffective but not big. Then $\mathrm{mob}(\alpha)=0.$
Since $\alpha=P_\sigma(\alpha)+N_\sigma(\alpha)$ and both $P_\sigma(\alpha)$ and $N_\sigma(\alpha)$ are pseudoeffective, $P_\sigma(\alpha)$ must be not big, otherwise, $\alpha$ would be big. Therefore, $\mathrm{mob}\bigl(P_\sigma(\alpha)\bigr)=\mathrm{mob}(\alpha).$
\end{proof}

\subsection{Iitaka dimension under the $\sigma$-decomposition}

Let us recall the definition of the Iitaka dimension for numerical cycle classes.

\begin{definition}[{cf. \cite[Definition 1.1]{Leh19}}] \label{def4.6}
Let $\alpha\in N_k(X)_{\mathbb Z}.$
If some positive multiple of $\alpha$ is represented by an integral effective cycle, the \emph{Iitaka dimension} of $\alpha$ is defined as
$$\kappa(\alpha) :=(n-k) \cdot \sup  \left\{ r\in\mathbb R_{\geq 0} \;\middle|\; \limsup_{m\to\infty} \frac{\mathrm{mc}(m\alpha)}{m^r}>0 \right\}.$$
Otherwise, we set
$\kappa(\alpha):=-\infty.$
\end{definition}
If some positive integer multiple of $\alpha$ has an effective integral representative but $\mathrm{mc}(m\alpha)=0$ for every positive integer $m$,
we set $\kappa(\alpha)=0$.
For a rational class $\alpha\in N_k(X)_{\mathbb Q}$, choose a positive integer $m$ such that $m\alpha\in N_k(X)_{\mathbb Z},$ and define $\kappa(\alpha) :=\kappa(m\alpha).$
This is independent of the choice of $m$, since the Iitaka dimension is invariant under multiplication by a positive integer, see \cite[Lemma~3.1]{Leh19}. 

By definition, $\kappa(\alpha)\in \mathbb{R}_{\geq 0}\cup\{-\infty\}$. Lehmann conjectured that $\kappa(\alpha)\in\mathbb{Z}_{\geq 0}\cup\{-\infty\}$ (see \cite[Conjecture~1.2]{Leh19}). 

We next study the behavior of the Iitaka dimension under the $\sigma$-decomposition for pseudoeffective rational cycle classes.

\begin{lemma}\label{lemS4}
Let $\alpha\in\overline{\mathrm{Eff}}_k(X)$ with $|\alpha|_{\mathrm{num}}\neq \varnothing$. Then, for every $Z\in|\alpha|_{\mathrm{num}}$ and every irreducible $k$-dimensional subvariety $V$ of $X$, we have $\sigma_V(\alpha)\leq\mathrm{mult}_V(Z).$
\end{lemma}

\begin{proof}
Fix an ample Cartier divisor $H$. For each $\varepsilon>0$,
choose an effective real $k$-cycle $T_\varepsilon$
representing $\varepsilon[H^{n-k}]$ such that $V$ is not
a component of $T_\varepsilon$. Then we have
$Z+T_\varepsilon \in |\alpha+\varepsilon H^{n-k}|_{\mathrm{num}}$
and
$$\sigma_V(\alpha+\varepsilon H^{n-k})\leq \mathrm{mult}_V(Z).$$
Letting $\varepsilon\to0^+$ gives the desired result.
\end{proof}

\begin{theorem} \label{iitaka dim}
Let $\alpha\in N_k(X)_{\mathbb Q}\cap \overline{\mathrm{Eff}}_k(X)$
and assume that $N_\sigma(\alpha)\in N_k(X)_\mathbb{Q}$. Then
$$\kappa\bigl(P_\sigma(\alpha)\bigr) = \kappa(\alpha).$$
\end{theorem}
\begin{proof}

Let $\Delta:=\Delta_\sigma(\alpha)=\sum_{i=1}^r a_iV_i,$ 
where $V_i$ are distinct irreducible $k$-dimensional subvarieties and $a_i=\sigma_{V_i}(\alpha)>0$, and $P:=P_\sigma(\alpha)$. Thus $P=\alpha-[\Delta]$. 
By Corollary \ref{cor:linear-independence}, the classes $[V_1],\ldots,[V_r]$ are linearly independent. Since $N_\sigma(\alpha)\in N_k(X)_{\mathbb Q}$ and $[V_i]\in N_k(X)_{\mathbb Q}$ for every $i$, it follows that $a_i\in\mathbb Q$ for every $i$. 
We may choose a positive integer $d$ such that
$d\alpha\in N_k(X)_{\mathbb Z},$ and $d\Delta=\sum_{i=1}^r f_iV_i$ is an effective integral cycle, where $f_i=da_i$.
It follows that $dP=d\alpha-[d\Delta]\in N_k(X)_{\mathbb Z}.$
Let $E_\mathbb Z (\gamma)=\{Z\in Z_k(X)|Z\geq0, [Z]=\gamma\}$ be the set of integral effective cycles whose numerical class is $\gamma$.
We first claim that there is a bijection between $E_\mathbb Z(mdP)$ and $E_\mathbb Z (md\alpha)$ for any positive integer $m$.
Consider the map $E_\mathbb Z(mdP)\to E_\mathbb Z(md\alpha)$ given by $W\mapsto W+md\Delta$. 
If we choose any $W\in E_{\mathbb Z}(mdP)$, then $W+md\Delta$ is an effective integral cycle and $[W+md\Delta]=mdP+m[d\Delta]=md\alpha.$ Conversely, let $Z\in E_\mathbb Z(md\alpha).$
 By lemma \ref{lemS4} and homogeneity of asymptotic multiplicities, for every $i$, we have $$\mathrm{mult}_{V_i}(Z)\geq \sigma_{V_i}(md\alpha) =md\sigma_{V_i}(\alpha)=m f_i.$$
 Hence $Z\geq md\Delta$ coefficientwise. Therefore $Z- md\Delta$ is an effective integral cycle, and $$[Z-md\Delta]=md\alpha - m[d\Delta]=mdP.$$ Thus, the inverse map is $Z\mapsto Z-md\Delta$, which proves the claim.
In particular, $E_\mathbb Z(md\alpha)=\varnothing$ if and only if $E_\mathbb Z(mdP)=\varnothing$, for every $m\geq1$.
\vskip 0.1in
For a fixed $m\geq1$, since $k<n$, the complement $X\setminus \mathrm{Supp}(d\Delta)$ is a dense open subset of $X$. We first verify that the inverse map $Z\mapsto Z-md\Delta$ can also be applied to families of effective integral cycles. 
Let $p\colon U\to T$ be a family of effective integral $k$-cycles of numerical class
$md\alpha$, where $T$ is integral and $U\subseteq T\times X$ is reduced. 
Let $U_j$ be the irreducible components of $U$, with their assigned positive integer multiplicities. Each $U_j\to T$ is flat and surjective of relative dimension $k$. (See Definition \ref{movable-cone} for the definition of $p$.) 

By above claim, every cycle-theoretic fiber $Z_t$ contains $md\Delta$.
Consequently, for each $i$, $T\times V_i\subseteq U.$
Since $T\times V_i$ is irreducible and has dimension $\dim T+k$, it is an irreducible component of $U$. Let $c_i$ denote its assigned multiplicity.
For any other component $U_j\neq T\times V_i$, the intersection $U_j\cap(T\times V_i)$ is a proper closed subset of $T\times V_i$. Its general fiber over $T$ therefore has dimension at most $k-1$, or is empty. Hence no such component contributes $V_i$ to a general cycle-theoretic fiber. It follows that the coefficient of $V_i$ in a general fiber is exactly $c_i$.
Since every fiber contains $m f_iV_i$, we obtain $c_i\geq m f_i.$

Now, for each $i$, replace the assigned multiplicity $c_i$ of $T\times V_i$ by $c_i-mf_i$, leaving all other multiplicities unchanged, and omit any component whose new multiplicity is zero. Let $U'= \bigcup_{j}U_j$ be the reduced union of the remaining components. The projections $U_j\to T$ remain flat and dominant of relative dimension $k$. Hence this construction defines a residual family $p'\colon U'\to T$ whose cycle-theoretic fibers are
$Z_t-md\Delta$. In particular, it is a family of effective cycles with integer coefficients and numerical class $mdP$. By construction,
$U\cap(T\times (X\setminus\mathrm{Supp}(d\Delta)))=U'\cap(T\times (X\setminus\mathrm{Supp}(d\Delta))).$
Thus, for every $b\geq1$, the incidence maps
$\underbrace{U\times_T\cdots\times_T U}_{b\text{ factors}}\rightarrow X^b,$
and
$\underbrace{U'\times_T\cdots\times_T U'}_{b\text{ factors}}\rightarrow X^b$ agree over the dense open subset $(X\setminus\mathrm{Supp}(d\Delta))^b$.
Consequently, one is dominant if and only if the other is, and hence, we have $\mathrm{mc}(p)=\mathrm{mc}(p')$.
If the residual family is zero, then $U'=\varnothing$  
so that both families have mobility count zero.

Conversely, adding the constant cycle $md\Delta$ to a family of effective integral cycles of class $mdP$ gives a family of class $md\alpha$. This is obtained by adjoining the constant components $T\times V_i$ with multiplicities $m f_i$, or increasing their multiplicities if they are already present. The incidence maps of the resulting family agree with those of the original family over $(X\setminus \mathrm{Supp}(d\Delta))^b$.
Taking the maximal mobility counts over all such families
gives $\mathrm{mc}(md\alpha)=\mathrm{mc}(mdP)$ for every $m\geq1,$ where the mobility count is taken to be zero when the effective integral system is empty.
\vskip 0.1in
By our first claim, some positive multiple of $d\alpha$ is represented by an effective integral cycle if and only if some positive multiple of $dP$ is so represented.
If neither has such a representative, then $\kappa(d\alpha)=\kappa(dP)=-\infty.$
Otherwise, their mobility count sequences agree term by term. Thus, they have the same growth exponent in the definition of the Iitaka dimension, and hence, $\kappa(d\alpha)=\kappa(dP).$
This also includes the case where all the mobility counts vanish, in which case, both Iitaka dimensions are zero.

Finally, by \cite[Lemma 3.1]{Leh19}, we conclude that
$\kappa(\alpha)=\kappa(d\alpha)=\kappa(dP)=\kappa(P_\sigma(\alpha)).$
\end{proof}

\begin{remark}
Even though we do not know whether $\kappa(\alpha)$ is an integer or not, the positive part still preserves the Iitaka dimension.
\end{remark}

\section{Birational behavior of the $\sigma$-decomposition}
We study the behavior of the $\sigma$-decomposition of numerical cycle classes under birational morphisms. Our goal is to obtain a numerical analogue in higher codimension of Nakayama’s pullback result for divisors. By assuming that the numerical pullback is pseudoeffective, we obtain a numerical analogue of the effectivity conclusion for cycle classes in higher codimension. 

We will assume the following conditions for a given birational morphism throughout this section.

\begin{condition}\label{Nota} Let $\mu\colon Y \to X$ be a birational morphism between smooth projective varieties of dimension $n$ over an algebraically closed field. Let $U$ be the largest open subset of $X$ over which $\mu$ is an isomorphism. We define the exceptional locus of $\mu$ by $\mathrm{Exc}(\mu):=Y\setminus\mu^{-1}(U)$. Then $Y\setminus \mathrm{Exc}(\mu)=\mu^{-1}(U)$ and $U=X\setminus\mu\bigl(\mathrm{Exc}(\mu)\bigr).$ The restriction of $\mu$ induces an isomorphism $\mu_U:=\mu|_{\mu^{-1}(U)}$. 
\end{condition}
Then the following result describes the exceptional locus of $\mu$ explicitly.

\begin{lemma}\label{Bir}
Let $\mu\colon Y\to X$ be a birational morphism between smooth projective varieties, and let $\beta\in\overline{\mathrm{Eff}}_k(Y).$ Set $\alpha:=\mu_*\beta.$ Let $V$ be an irreducible $k$-dimensional subvariety of $X$ such that $\mu$ is an isomorphism at the generic point of $V$, and let $\widetilde V=\overline{\mu^{-1}(V\cap U)}$ be the strict transform of $V$ in $Y$. Then
$$\sigma_V(\alpha)\leq \sigma_{\widetilde V}(\beta).$$
\end{lemma}
\begin{proof}We first assume that $\beta\in\mathrm{Big}_k(Y).$
Let $Z\in|\beta|_{\mathrm{num}}.$ Since $Z\geq0$ and $[Z]=\beta$, we have
$\mu_*Z\geq0$ and $[\mu_*Z]=\mu_*\beta=\alpha.$
Hence $\mu_*Z\in|\alpha|_{\mathrm{num}}.$
Since $\mu$ is an isomorphism at the generic point of $V$, the
coefficient of $V$ in $\mu_*Z$ is equal to the coefficient of
$\widetilde V$ in $Z$. Thus 
$$\mathrm{mult}_V(\mu_*Z) = \mathrm{mult}_{\widetilde V}(Z).$$
Therefore $\sigma_V(\alpha) \leq \mathrm{mult}_{\widetilde V}(Z).$
Taking the infimum over all
$Z\in|\beta|_{\mathrm{num}}$ gives $\sigma_V(\alpha) \leq \sigma_{\widetilde V}(\beta).$

Now, we prove for the boundary case $\beta\in\overline{\mathrm{Eff}}_k(Y)\setminus \mathrm{Big}_k(Y).$ Choose an ample divisor $H$ on $Y$ and let $\omega_H=H^{n-k}.$
For every $\varepsilon>0$, we let $\beta_\varepsilon = \beta+\varepsilon \omega_H.$

Since $\beta$ is pseudoeffective and $\omega_H$ is big, the class $\beta_\varepsilon$ is big. 
Let $\alpha_\varepsilon=\mu_*\beta_\varepsilon$. Then
\[
\alpha_\varepsilon=\mu_*\beta_\epsilon
=\mu_*\beta+\varepsilon\mu_*\omega_H
=\alpha+\varepsilon\eta,
\]
where $\eta=\mu_*\omega_H$. 
Since $\mu$ is birational and $\omega_H$ is big, $\eta\in \overline{\mathrm{Eff}}_k(X)$ and big. 
As $\alpha$ is pseudoeffective, it follows that $\alpha_\varepsilon=\alpha+\varepsilon\eta$ is big for every $\varepsilon>0$. Therefore, the first part of the proof applies to $\beta_\varepsilon$ and $\alpha_\varepsilon$, and then we obtain
$\sigma_V(\alpha_\varepsilon) \leq \sigma_{\widetilde V}(\beta_\varepsilon).$
Thus,
$$\sigma_V(\alpha+\varepsilon\eta)\leq
\sigma_{\widetilde V}(\beta+\varepsilon \omega_H).$$
By letting $\varepsilon\to0^+$, the right-hand side converges to $\sigma_{\widetilde V}(\beta)$ by the definition of the asymptotic multiplicity for pseudoeffective classes. On the other hand, since $\eta$ is big, Lemma \ref{continuity}-(b) yields
$$\lim_{\varepsilon\to0^+}\sigma_V(\alpha+\varepsilon\eta) =\sigma_V(\alpha).$$
Therefore, passing to the limit in the above inequality,
we obtain
$\sigma_V(\alpha)\leq \sigma_{\widetilde V}(\beta).$
\end{proof}

\begin{lemma}\label{exceptional}
    For each fixed $1 \leq k \leq n-1,$ we have
$$\displaystyle \mathrm{Exc}(\mu)=\overline{\bigcup_{\substack{    V\subseteq Y\ \mathrm{irreducible\ closed}\\  \dim V=k,\;\dim\mu(V)<k }}V}^{\,Y},$$ where the Zariski closure is taken in $Y$.
\end{lemma} 
\begin{proof}
Let $k$ be an integer such that $1 \leq k \leq n-1$. For a notational convenience, let $$S_k=\displaystyle\bigcup_{\substack{ V\subseteq Y\ \mathrm{irreducible\ closed}\\ \dim V=k,\;\dim\mu(V)<k }}V.$$
\vskip 0.1in
Suppose that $V\subseteq Y$ is an irreducible closed subset with $\dim V=k$ and $\dim \mu(V)<k.$ We first prove that $V\subseteq\mathrm{Exc}(\mu)=Y\setminus\mu^{-1}(U).$ Suppose on the contrary that $V\not\subseteq \mathrm{Exc}(\mu)$. Then $V\cap \mu^{-1}(U)$ is a nonempty open subset of $V$, and hence, $\dim (V\cap \mu^{-1}(U))=k$. Since $\mu$ is an isomorphism on $\mu^{-1}(U)$, we have $\dim \mu(V\cap \mu^{-1}(U))=k$. Then since $\mu(V\cap \mu^{-1}(U))\subseteq \mu(V)$, we have $\dim \mu(V) \geq k$, which contradicts the assumption that $\dim \mu(V)<k.$ Since $V$ was arbitrary, it follows that $\displaystyle \overline{S_k}^{\,Y} \subseteq \mathrm{Exc}(\mu)$. 

Now, we prove the reverse inclusion. If \(\mathrm{Exc}(\mu)=\varnothing\), the assertion is immediate. Since $\mathrm{Exc}(\mu)=Y\setminus\mu^{-1}(U)$ is closed in $Y$, which is Noetherian, it has finitely many irreducible components so that we may write $\mathrm{Exc}(\mu) =E_1\cup\ldots \cup E_r$ for some $r \geq 1.$ In the view of \cite[Tags 0EA4 and 0BFP]{stacks proj}, we have $\dim E_i=n-1.$
Moreover, since $\mu(E_i)\subseteq X\setminus U$ and $\mathrm{codim}_X(X\setminus U)\geq 2$, it follows that $\mathrm{codim}_X(\mu(E_i))\geq 2$, and hence, we conclude that $E_i$ is a $\mu$-exceptional prime divisor.
Thus, it suffices to show that
$E_i\subseteq\overline{S_k}^{\,Y}$ for every $i$. To prove the assertion, fix an exceptional prime divisor $E_i$, and let $y\in E_i$ be a closed point, and let $x=\mu(y)$.
We show that $y$ lies on an irreducible closed $k$-dimensional subvariety $V\subseteq E_i$ satisfying $\dim\mu(V)<k$.

\smallskip
\noindent
\emph{Case 1: $\dim \mu(E_i)<k$.}
Intersect $E_i$ with $(\dim E_i-k)$ general hyperplanes through $y$.
Let $V\subseteq E_i$ be an irreducible component of this intersection containing $y$.
Then $\dim\mu(V)\leq\dim \mu(E_i)<k.$
Thus $V$ is included in the union defining $S_k$, and
$y\in S_k$.

\smallskip
\noindent
\emph{Case 2: $\dim \mu(E_i)\geq k$.}
Let $q=\dim \mu(E_i)-k+1$.
Choose a projective embedding $X\hookrightarrow\mathbb P^N$ and general hyperplanes $H_1,\ldots,H_q$ through $x$ such that $T:=\mu(E_i)\cap H_1\cap\cdots\cap H_q$ with 
$\dim T =k-1$.

Consider the closed subscheme $Z:=\mu^{-1}(T)\cap E_i \subseteq E_i.$
Then $Z$ contains $y$ and is locally defined in $E_i$ by
the $q$ pulled-back hyperplane equations, say $g_1,\ldots,g_q\in\mathfrak m_{E_i,y}$.
Since $y$ is a closed point of the irreducible variety $E_i$, we have $\dim\mathcal O_{E_i,y}=n-1.$ It follows that
\[
\begin{aligned}
    \dim\mathcal O_{Z,y}= \dim \mathcal O_{E_i,y}/(g_1,\ldots,g_q)
    &\geq \dim\mathcal O_{E_i,y}-q\\
    &=(n-1)-(\dim \mu(E_i)-k+1)\\
    &=n-\dim \mu(E_i)+k-2\\
    &\geq k.
\end{aligned}
\]
Thus $Z$ has an irreducible component $W$ through $y$
of dimension at least $k$.
Taking further hyperplane sections through $y$, if necessary, yields an irreducible $k$-dimensional subvariety $V\subseteq W$ containing $y$.
Since $\mu(V)\subseteq T$, we obtain $\dim\mu(V)\leq\dim T=k-1<k.$
Thus, $y\in S_k$.
\vskip 0.1in
From \emph{Case 1} and \emph{Case 2}, we see that every closed point of $E_i$ belongs to $S_k$ for each $i$. Since closed points are Zariski dense in $E_i$, we have
$\mathrm{Exc}(\mu) = \bigcup_{i=1}^r E_i\subseteq \overline{S_k}^{\,Y}.$
\vskip 0.1in
This completes the proof.
\end{proof}
Note that, when $k=n-1$, the subvarieties appearing in the above union are precisely the $\mu$-exceptional prime divisors.
\vskip 0.1in
As a consequence of Lemma~\ref{Bir}, we obtain the following lemma.
\begin{lemma}\label{pullback mult}
Let $\mu\colon Y \to X$ be a birational morphism between smooth projective varieties, and let $\alpha\in \overline{\mathrm{Eff}}_k(X)$. Assume that $\mu^*\alpha \in \overline{\mathrm{Eff}}_k(Y)$. Let $V\subseteq X$ be an irreducible $k$-dimensional subvariety such that $V\not\subseteq\mu\bigl(\mathrm{Exc}(\mu)\bigr)$, and let $\widetilde V$ be strict transform of $V$. 
Then 
$$\sigma_V(\alpha) \leq \sigma_{\widetilde V}(\mu^*\alpha).$$
\end{lemma}
\begin{proof}
    Let $\beta = \mu^*\alpha$ which is pseudoeffective by assumption. Since $\mu$ is birational, the projection formula gives $\mu_*\beta=\mu_*\mu^*\alpha=\alpha.$
Applying Lemma \ref{Bir}, we obtain 
$$\sigma_V(\alpha)=\sigma_V(\mu_*\beta) \leq \sigma_{\widetilde V}(\beta)=\sigma_{\widetilde V}(\mu^*\alpha).$$
This completes the proof.
\end{proof}

We first recall the following result from \cite{Nak04} on the behavior of divisorial Zariski decomposition under birational pullback. 
\begin{theorem}[{\cite[Theorem~III.5.16]{Nak04}}]\label{nak bir}
Let $f \colon Y\to X$ be a birational morphism between smooth projective varieties, and let $D$ be a pseudoeffective $\mathbb{R}$-divisor on $X$.
Then $N_\sigma(f^*D)-f^*N_\sigma(D)$ is an effective $f$-exceptional $\mathbb{R}$-divisor.
\end{theorem}

Theorem \ref{nak bir} does not extend in full generality to higher codimension cycle classes, even when the numerical pullback class is pseudoeffective. 
The following example shows this failure. 

\begin{example} \label{ex5}
Let $K=\mathbb{C}$. Let
$\pi:X:=\mathrm{Bl}_{p_1,p_2}\mathbb P^3 \rightarrow \mathbb P^3$ be the blow-up at two distinct points $p_1$ and $p_2$. Let $H:=\pi^*\mathcal O_{\mathbb P^3}(1)$, and let $E_{p_1}$ and $E_{p_2}$ denote the coresponding exceptional divisors, and let $C$ be the strict transform of the line $L$ joining $p_1$ and $p_2$ in $X$. We consider the pseudoeffective curve class
$\alpha:=[C]\in\overline{\mathrm{Eff}}_1(X).$

Fix an ample Cartier divisor $A$ on $X$ and let $\omega=[A^2]$. For $\varepsilon>0$, write an effective representative of $\alpha+\varepsilon \omega$ as 
$Z=aC+R,$ where $a=\mathrm{mult}_C(Z)$, and $R$ is effective and does not contain $C$.
Then, we obtain $$-1+\varepsilon D\cdot\omega=D\cdot Z =-a+D\cdot R\geq-a.$$
Thus, $\mathrm{mult}_C(Z)\geq1-\varepsilon D\cdot\omega.$
Taking the infimum over all such $Z$ and letting $\varepsilon\to0^+$ gives $\sigma_C(\alpha)\geq1$.
On the other hand, the coefficient bound applied to the effective representative $C$ gives
$\sigma_C(\alpha)\leq1,~\sigma_\Gamma(\alpha)=0$ for every $\Gamma\neq C.$
Hence $N_\sigma(\alpha)=[C]$ and $P_\sigma(\alpha)=0$.

Choose a point $x\in C\setminus(E_{p_1}\cup E_{p_2})$, and let
$f\colon Y:=\mathrm{Bl}_xX\rightarrow X$ be the blow-up at $x$.
Denote the exceptional divisor by $F\cong\mathbb P^2$, the strict transform of $C$ by $\widetilde C$, and the numerical class of a line in $F$ by $\ell\in N_1(Y)$. Since $C$ is smooth at $x$, the point-blow-up formula gives
   $\beta:=f^*\alpha=[\widetilde C]+\ell.$
In particular, $\beta$ is pseudoeffective.

We claim that $N_\sigma(\beta)=[\widetilde C].$ For every line $\Lambda\subseteq F$, the effective cycle $\widetilde C+\Lambda$ represents $\beta$. Lemma \ref{lemS4} therefore gives $\sigma_{\widetilde C}(\beta)\leq1.$
For any irreducible curve $W\neq\widetilde C$, we may choose $\Lambda$ so that $W$ is not a component of $\widetilde C+\Lambda$. Hence $\sigma_W(\beta)=0.$
Finally, since $f_*\beta=\alpha$ and $f$ is an isomorphism at the generic point of $C$, Lemma \ref{Bir} gives
$1=\sigma_C(\alpha)\leq\sigma_{\widetilde C}(\beta).$
Combining the two inequalities, we obtain $\sigma_{\widetilde C}(\beta)=1.$
Since $\sigma_W(\beta)=0$ for every irreducible curve $W\neq\widetilde C$, it follows that $N_\sigma(\beta)= N_\sigma(f^*\alpha)=[\widetilde C]$.
It follows that $$N_\sigma(f^*\alpha)-f^*(N_\sigma(\alpha))=[\widetilde C]-f^*\alpha =[\widetilde{C}]-([\widetilde{C}]+\ell)=-\ell\notin \overline{\mathrm{Eff}}_1(Y).$$
\end{example}
We establish a weaker comparison over the isomorphism locus.
\begin{theorem} \label{thm:pullback}
 Let $\mu \colon Y\to X$ be a birational morphism between smooth projective varieties of dimension $n$. We use the same notation for $U$ and $\mu_U$ as in Condition \ref{Nota}. Let $1\leq k\leq n-1$ and let $\alpha\in\overline{\mathrm{Eff}}_k(X)$. Assume that $\mu^* \alpha \in \overline{\mathrm{Eff}}_k(Y).$ Then
$$ \Delta_\sigma(\mu^*\alpha)|_{\mu^{-1}(U)}-\mu_U^*\bigl(\Delta_\sigma(\alpha)|_U\bigr)$$ is an effective real $k$-cycle on $\mu^{-1}(U)$, where $N_\sigma(\alpha)=[\Delta_\sigma(\alpha)]$.
\end{theorem}  
\begin{proof}
For a subset $V$ of $X$, we denote by $\overline V^{\,X}$ the Zariski closure of $V$ in $X$.
Let $W \subseteq \mu^{-1}(U)$ be an irreducible closed $k$-dimensional subvariety, and let $V=\overline{\mu_U(W)}^{\,X}$. Since $\mu_U$ is the isomorphism, $V$ is the irreducible $k$-dimensional subvariety of $X$ such that $V\cap U=\overline{\mu_U(W)}^{\,X}\cap U=\overline{\mu_U(W)}^{\,U}=\mu_U(W)$. Then the strict transform of $V$ is $$\widetilde V=\overline{\mu^{-1}(V\cap U)}^{\,Y}=\overline{\mu^{-1}(\mu_U(W))}^{\,Y}=\overline{W}^{\,Y}.$$
Since $W$ is closed in $\mu^{-1}(U)$, it follows that 
$\widetilde V\cap \mu^{-1}(U)= \overline{W}^{\,Y}\cap \mu^{-1}(U) = \overline{W}^{\,\mu^{-1}(U)} =W.$
Now, by Lemma \ref{pullback mult}, we obtain $\sigma_V(\alpha)\leq \sigma_{\widetilde V}(\mu^*\alpha).$

Let $N_\sigma(\alpha)=[\Delta_\sigma(\alpha)],$ for some  $\Delta_\sigma(\alpha)=\displaystyle \sum_{{T\subset X},\\ \dim T=k} \sigma_T(\alpha)\cdot T$. Then, we have 
$$\Delta_\sigma(\alpha)|_U = \displaystyle \sum_{\substack{T\subseteq X,\;\dim T=k\\T\cap U\neq\varnothing}} \sigma_T(\alpha)\,\cdot (T\cap U),$$ and hence, $V\cap U$ has coefficient $\sigma_V(\alpha)$. If $T\neq V$ is another subvariety of $X$ such that $\mu_U^{-1}(T\cap U)=W$, applying $\mu_U$ gives $T\cap U=\mu_U(W)=V\cap U.$ By taking Zariski closure in $X$, we have $T=\overline{T\cap U}^X=\overline{V\cap U}^X=V.$ 
Since the pullback by the isomorphism $\mu_U$ preserves coefficients, we obtain 
$\mathrm{coeff}_{W}(\mu_U^*(\Delta_\sigma(\alpha)|_U))=\sigma_V(\alpha)$. 
If $\Delta_\sigma(\mu^*\alpha)=\displaystyle \sum_{j=1}^{s} b_j\cdot W_j$, where $b_j=\sigma_{W_j}(\mu^*\alpha)$, and then 
$$\Delta_\sigma(\mu^*\alpha)|_{\mu^{-1}(U)}=\displaystyle \sum_{1\leq j\leq s,\\\substack{W_j\cap \mu^{-1}(U)\neq\varnothing}} b_j\,\cdot (W_j\cap \mu^{-1}(U)).$$ 
Since the term $b_j\cdot W_j$ contributes to the coefficient of $W$ in the restricted cycle only when $W_j\cap \mu^{-1}(U)=W,$ and $W_j\cap \mu^{-1}(U)$ is nonempty open subset of $W_j$, $W_j\cap \mu^{-1}(U)$ is dense in $W_j$. Therefore, $W_j=\overline{W_j\cap\mu^{-1}(U)}^{\,Y}=\overline W^{\,Y}=\widetilde V,$ and hence, $b_j=\sigma_{W_j}(\mu^*\alpha)= \sigma_{\widetilde V}(\mu^*\alpha).$ 
Thus,
$\mathrm{coeff}_{W}(\mu_U^*(\Delta_\sigma(\alpha)|_U)) \leq \mathrm{coeff}_{W}(\Delta_\sigma(\mu^*\alpha)|_{\mu^{-1}(U)})$.
Then since $W$ was arbitrary, this completes the proof.
\end{proof}

Under the additional assumption on $Y$, we obtain the following a slightly stronger result.  
\begin{theorem}\label{global-pullback}
Let $Z$ be a smooth closed subvariety of $X$ with codimension $c\geq1$, and let $\mu \colon Y=\mathrm{Bl}_Z X\rightarrow X$ be the blow-up of $X$ along $Z$.
Let $\alpha\in\overline{\mathrm{Eff}}_k(X)$, and assume that $\mu^*\alpha\in\overline{\mathrm{Eff}}_k(Y)$.
Write $N_\sigma(\alpha)=\sum_{i=1}^r a_i \cdot [V_i]$ with $a_i>0.$ Suppose that, for every $1 \leq i \leq r$, either $V_i\cap Z=\varnothing$ or $\dim(V_i\cap Z)\leq k-c.$
Then $$N_\sigma(\mu^*\alpha)-\mu^*N_\sigma(\alpha)\in \mathrm{Eff}_k(Y).$$  
\end{theorem}

\begin{proof}
Let $\widetilde V_i$ be the strict transform of $V_i$.
The exceptional divisor of $\mu$ is a
$\mathbb P^{c-1}$-bundle over $Z$. Hence, whenever $V_i\cap Z\neq\varnothing$,
$\dim \mu^{-1}(V_i\cap Z) =\dim(V_i\cap Z)+c-1\leq k-1.$
By \cite[Theorem 6.7]{Ful98}, the difference $\mu^*[V_i]-[\widetilde V_i]$ is represented by a class supported on $\mu^{-1}(V_i\cap Z)$. Since $\dim \mu^{-1}(V_i \cap Z) \leq k-1,$ we have $\mu^*[V_i]=[\widetilde V_i].$
The same equality holds when $V_i\cap Z=\varnothing$, again in view of \cite[Theorem 6.7]{Ful98}.
\vskip 0.1in
Now, for each $1 \leq i \leq r$, since $V_i \not \subseteq Z$ by our assumption, $V_i$ meets $X\setminus Z$, and hence, it follows from Lemma \ref{pullback mult} that $a_i=\sigma_{V_i}(\alpha)\leq\sigma_{\widetilde V_i}(\mu^*\alpha).$ Thus, writing $N_{\sigma}(\mu^* \alpha) = [\Delta_\sigma(\mu^*\alpha)]$ for an effective cycle $\Delta_{\sigma}(\mu^*\alpha)$, the cycle
$\Delta_\sigma(\mu^*\alpha)- \sum_{i=1}^r a_i \cdot \widetilde V_i$ is effective. Its numerical class is
$N_\sigma(\mu^*\alpha)-\mu^*N_\sigma(\alpha),$ which proves the assertion.
\end{proof}

The following gives a concrete example for Theorem \ref{global-pullback} using blow-ups of $\mathbb{P}^3.$  
\begin{example}
    Let the base field $K$ be $\mathbb{C}$. Let $p_1,p_2,p_3\in \mathbb{P}^3$ be non collinear points and let $\pi \colon X=\mathrm{Bl}_{p_1,p_2}\mathbb P^3
    \rightarrow\mathbb P^3.$
    Indeed, let $C$ be the strict transform of the line $L$ in $\mathbb{P}^3$ joining $p_1$ and $p_2$ and let $\alpha=[C]$. We first show that $N_\sigma(\alpha)=[C]$.
    Let $H$ be the pulled back hyperplane and $E_1,E_2$ be the exceptional divisors of $p_1,p_2$.
    Let $D=H-E_1-E_2$. 
Then $D\cdot C= (H-E_1-E_2)\cdot C= H\cdot C-E_1\cdot C-E_2\cdot C=1-1-1=-1$ and we claim that $D\cdot W\geq 0$ for every irreducible curve $W\neq C$. Indeed, there are two cases to consider. If $W \subseteq E_1 \cup E_2,$ then we have $D \cdot W = \deg_{\mathbb{P}^2}W >0.$ Next, if $W \not \subseteq E_1 \cup E_2,$ then note that $\pi(W) \ne L,$ and hence, we may choose a point $q \in \pi(W) \setminus L$. Let $\Pi$ be a plane in $\mathbb{P}^3$ containing $L$ but misses $q.$ Then $\pi(W) \not \subseteq \Pi$ and its strict transform $\widetilde{\Pi}$ satisfies that $W \not \subseteq \widetilde{\Pi}$. Since $\Pi$ passes through $p_1, p_2$ with multiplicity one, we have $\widetilde{\Pi} \sim H-E_1 -E_2 = D.$ Then since $\widetilde{\Pi}$ does not contain $W$, in view of \cite[Tags 02T8 and 02T9]{stacks proj}, that 
$D \cdot W = \widetilde{\Pi} \cdot W \geq 0.$
\vskip 0.05in
Now, choose a very ample divisor $A$ on $X$ and let $\omega=[A^2]$. Take any effective representative $Z_\varepsilon\in |\alpha+\varepsilon \omega|_{\mathrm{num}},$ so that we may write $Z_\varepsilon=t_\varepsilon \cdot C+R_\varepsilon$ where $t_{\varepsilon} \geq 0$, and $R_\varepsilon$ is effective and has no irreducible component equal to $C$. Then by the above claim, we have $D \cdot R_{\varepsilon} \geq 0,$ and hence, 
 $$\mathrm{mult}_C(Z_{\varepsilon}) = t_{\varepsilon} \geq t_{\varepsilon}-D \cdot R_{\varepsilon} = - D \cdot Z_{\varepsilon} = -D \cdot (\alpha + \varepsilon \omega) = 1 -  \varepsilon(D \cdot  \omega).$$   
On the other hand, let $A_1, A_2 \in |A|$ be such that $C \not \subseteq A_1$ and $\dim (A_1 \cap A_2) = 1.$ Let $D^{\prime}$ be the effective curve cycle associated with the scheme-theoretic intersection $A_1 \cap A_2.$ Then by construction, we have $[D^{\prime}]=[A^2]=\omega$, $C+\varepsilon D^{\prime} \in |\alpha+\varepsilon \omega|_{\mathrm{num}},$ and $\mathrm{mult}_C(C+ \varepsilon D^{\prime})=1.$ Hence, it follows that
$$1 - \varepsilon (D \cdot \omega) \leq \inf_{Z \in |\alpha + \varepsilon \omega|_{\mathrm{num}}} \mathrm{mult}_C (Z) \leq 1,$$
and hence, by letting $\varepsilon \rightarrow 0^+,$ we obtain that $\sigma_C (\alpha) = 1.$ 
\vskip 0.05in
Finally, let $W \ne C$ be any fixed irreducible curve on $X.$ As before, let $A_1^{\prime}, A_2^{\prime} \in |A|$ be such that $W \not \subseteq A_1^{\prime}$ and $\dim(A_1^{\prime} \cap A_2^{\prime})=1,$ and then, let $D^{\prime \prime}$ be an effective curve cycle associated with the scheme-theoretic intersection $A_1^{\prime} \cap A_2^{\prime}.$ Then $[D^{\prime \prime}]=[A^2]=\omega, C+ \varepsilon D^{\prime \prime} \in |\alpha + \varepsilon\omega|_{\mathrm{num}},$ and $\mathrm{mult}_W (C+ \varepsilon  D^{\prime \prime}) = 0.$ Then, for every $\varepsilon>0,$ we have $\inf_{Z \in |\alpha + \varepsilon \omega|_{\mathrm{num}}} \mathrm{mult}_W (Z) = 0$ so that $\sigma_{W}(\alpha) = 0.$ Since $W \ne C$ was arbitrary, it follows that
$$N_{\sigma}(\alpha) = \sum_{W} \sigma_W(\alpha) \cdot [W] = [C] = \alpha,$$
which proves our claim.
\vskip 0.05in
Next, let $r \in X$ be such that $\pi(r)=p_3,$ and let $\mu \colon Y = \mathrm{Bl}_{r} X \rightarrow X.$ Also, let $\widetilde{C}$ be the strict transform of $C$. Then since $p_3 \not \in L$, by assumption, we have $r \not \in C,$ and then, we compute that $\mu^* \alpha = \mu^* ([C]) = [\widetilde{C}]$. Now, we prove that $N_{\sigma}(\mu^* \alpha)=[\widetilde{C}]$. Indeed, in view of Lemma \ref{pullback mult}, we have
$$ 1= \sigma_C (\alpha) \leq \sigma_{\widetilde{C}}(\mu^* \alpha) \leq 1$$
so that $\sigma_{\widetilde{C}}(\mu^* \alpha) = 1$. On the other hand, for any fixed irreducible curve $W \ne \widetilde{C}$ on $Y,$ as before, we compute that $\sigma_{W}(\mu^* \alpha) =0.$ Hence, it follows that
$$N_{\sigma}(\mu^* \alpha) = \sum_{W} \sigma_W (\mu^* \alpha) \cdot [W] = [\widetilde{C}] = \mu^* \alpha ,$$
as desired. In particular, we obtain that $P_{\sigma}(\mu^* \alpha) = 0$ and 
$$N_{\sigma}(\mu^* \alpha) -\mu^* N_{\sigma}(\alpha) =  N_{\sigma}(\mu^* \alpha) - \mu^* \alpha = -P_{\sigma}(\mu^* \alpha) = 0 \in \mathrm{Eff}_1(Y).$$
\end{example}
The above example shows that there is a case where the negative part is preserved by a birational pullback.

\section{The restricted base locus and the $\sigma$-decomposition}
From now on, we assume that the base field $K$ is uncountable and that $X$ is a smooth projective variety of dimension $n$. Let $k$ be an integer such that $1\leq k\leq n-1$. In the divisor case, the negative part of divisorial Zariski decomposition admits an interpretation in terms of asymptotic base loci. In particular, for a pseudoeffective divisor $D$, the support of $N_\sigma(D)$ coincides with the divisorial part of the restricted base locus $\mathbf B_-(D).$ (see \cite[Theorem~4.1]{KL17} and \cite[III.1.4, III.1.9, V.1.3]{Nak04})

This suggests asking whether a similar description holds for numerical cycle classes of arbitrary codimension. In this section, we study the relationship between the negative part $N_\sigma(\alpha)$ and the restricted base locus $\mathbf B_-(\alpha)$ for a pseudoeffective numerical $k$-cycle class $\alpha$. We first recall the relevant notions on numerical base loci introduced by Lopez in \cite{Lopez22}.

\begin{definition}[{cf. \cite[Definition 1.1]{Lopez22}}]
Let $\alpha\in N_k(X)$. The \emph{restricted base locus} of $\alpha$ is defined as
\[
\mathbf{B}_{-}(\alpha) := \bigcup_{A_1,\ldots,A_{n-k}} \mathbf{B}_{\mathrm{num}} \bigl(\alpha+[A_1\cdots A_{n-k}]\bigr),
\]
where $A_1,\ldots,A_{n-k}$ run over all ample
$\mathbb{R}$-Cartier divisors on $X$.
\end{definition}

\begin{definition}
Let $\alpha\in\overline{\mathrm{Eff}}_k(X)$ and let  $1\leq k\leq n-1$.
We define the \emph{$k$-dimensional part of the restricted base locus} of $\alpha$ by
$$\mathbf B_-^{[k]}(\alpha) := \bigcup_{\substack{V\subset X\ \mathrm{irreducible}\\ \dim V=k,\; V\subseteq \mathbf B_-(\alpha)}} V.$$

\end{definition}

\begin{lemma}\label{lem:countable-union}
Let $V$ be an irreducible subvariety of $X$. Suppose that $V\subseteq \bigcup_{m=1}^{\infty} Z_m,$
where each $Z_m$ is a closed subset of an ambient variety. Then there
exists $m_0\geq 1$ such that $V\subseteq Z_{m_0}.$
\end{lemma}

\begin{proof}
Suppose that $V\nsubseteq Z_{m}$ for every $m$. 
Then $V\cap Z_m$ would be a proper closed subset of $V$, and hence $V=\bigcup_{m=1}^{\infty}(V\cap Z_m)$ would express the irreducible variety $V$ as a countable union of proper closed subsets. This is impossible over an uncountable algebraically closed field.
\end{proof}

\begin{definition}[{cf. \cite[Definition 1.2]{Lopez22}}]\label{PK}
Let $k$ be an integer such that $1\leq k\leq n-1.$
Set
\[
P_k(X):=\left\{\alpha\in N_k(X)\;\middle|\;
\begin{array}{l}
\text{there exist ample $\mathbb{R}$-Cartier $\mathbb{R}$-divisors } A_1,\ldots,A_{n-k}\text{ on }X, \text{and }\\[2mm] \beta\in N_k(X)\text{ with } \mathbf{B}_{\mathrm{num}}(\beta)=\varnothing,
\text{such that } \alpha=[A_1\cdots A_{n-k}]+\beta
\end{array}
\right\}.
\]
\end{definition}
\begin{definition}[{cf. \cite[Definition~7.1]{Lopez22}}]
The cone of numerically semiample $k$-cycle classes is defined as
\[
\mathrm{NSA}_k(X) :=\left\{ \alpha\in N_k(X) \;\middle|\; \mathbf B_{\mathrm{num}}(\alpha)=\varnothing \right\}.
\]
\end{definition}
\begin{remark}\label{NSA}
By \cite[Theorem~1]{Lopez22}, the cone \(P_k(X)\) is an open cone in \(N_k(X)\). Moreover, by \cite[Lemma~7.2]{Lopez22}, if $X$ is smooth, then
$P_k(X)= \mathrm{Int}(\mathrm{NSA}_k(X)).$
In particular, every class \(\gamma\in P_k(X)\) has empty numerical stable base locus, $B_{\mathrm{num}}(\gamma)=\varnothing.$
\end{remark}

We first note the following simple consequence of the openness of $P_k(X)$

\begin{lemma}\label{lem 6a}
Let $\gamma \in P_k(X)$ and let $\xi \in N_k(X)$. Then there exists $\delta>0$ such that $\gamma+t\xi \in P_k(X)$ for every $t\in \mathbb R$ with $|t|<\delta.$
\end{lemma}
\begin{proof}
We fix $\xi\in N_k(X)$ and consider the continuous map $\phi\colon \mathbb{R} \rightarrow N_k(X)$ given by $\phi(t)=\gamma+t\xi$. Since $\gamma\in P_k(X),$ we have $0\in \phi^{-1}\bigl(P_k(X)\bigr).$
Since $P_k(X)$ is open and $\phi$ is continuous, the preimage $\phi^{-1}\bigl(P_k(X)\bigr)$ containing $0$ is open in $\mathbb R$.
Hence there exists $\delta>0$ such that $(-\delta,\delta) \subseteq \phi^{-1}\bigl(P_k(X)\bigr)$. Therefore, $\gamma+t\xi\in P_k(X)$ for every $t\in\mathbb R$ with $|t|<\delta$.
\end{proof}

We are now ready to prove our main theorem of this section.

\begin{theorem}\label{thm6}
Let $\alpha\in\overline{\mathrm{Eff}}_k(X).$
Then we have $\mathbf B_-^{[k]}(\alpha) = \mathrm{Supp}N_\sigma(\alpha).$

Equivalently, for every irreducible $k$-dimensional subvariety
$V$ of $X$, $V\subseteq\mathbf B_-(\alpha)$ if and only if $\sigma_V(\alpha)>0.$
\end{theorem}

\begin{proof}
Fix an ample divisor $H$ on $X$ and let $\omega_H =[H^{n-k}]\in N_k(X).$
We prove that
$\mathrm{Supp}N_\sigma(\alpha) \subseteq \mathbf B_-^{[k]}(\alpha)$ first. Let $V\subset X$ be an irreducible $k$-dimensional subvariety such that $\sigma_V(\alpha)>0.$
By definition,
\[
\sigma_V(\alpha) = \lim_{\varepsilon\to0^+} \sigma_V(\alpha+\varepsilon \omega_H).
\]
Hence, for every sufficiently small $\varepsilon>0$, $\sigma_V(\alpha+\varepsilon \omega_H)>0.$
Consequently, every effective $\mathbb R$-cycle $Z$ satisfying $[Z]=\alpha+\varepsilon \omega_H$ has $\mathrm{mult}_V(Z)>0.$
Thus $V\subseteq \mathbf B_{\mathrm{num}} (\alpha+\varepsilon \omega_H).$
Since $\varepsilon \omega_H$ is the class of a complete intersection of ample $\mathbb R$- divisors, the definition of the restricted base locus gives
$$\mathbf B_{\mathrm{num}} (\alpha+\varepsilon\omega_H) \subseteq \mathbf B_-(\alpha).$$
Therefore $V\subseteq\mathbf B_-(\alpha)$, which proves the first inclusion.

We now prove the converse. Let $V\subset X$ be an irreducible $k$-dimensional subvariety such that $V\subseteq\mathbf B_-(\alpha).$
By \cite[Proposition 4.1(vi)]{Lopez22}, we have
$$\mathbf B_-(\alpha)=  \bigcup_{m\geq1} \mathbf B_{\mathrm{num}} \left( \alpha+\frac1m\omega_H \right).$$

For each $m\geq1$, since $\mathbf B_{\mathrm{num}} \left( \alpha+\frac1m\omega_H \right)$ is closed, Lemma~\ref{lem:countable-union} implies that there exists an integer
$m_0\geq1$ such that
$V\subseteq \mathbf B_{\mathrm{num}} \left( \alpha+\frac1{m_0}\omega_H \right).$
For convenience, let $\delta=\frac1{m_0}.$ Now, suppose on the contrary that $\sigma_V(\alpha)=0.$
Let $\eta:=\frac{\delta}{2}$.
By subadditivity, $0\leq\sigma_V(\alpha+\eta\omega_H)
\leq\sigma_V(\alpha)+\eta\sigma_V(\omega_H)=0.$ Since $\frac{\delta}{2}\omega_H=[\bigl(\frac{\delta}{2}H\bigr)\cdot H^{n-k-1}] \in P_k(X)$, Lemma \ref{lem 6a} implies that there exists $c>0$ such that $\frac{\delta}{2}\omega_H+t[V]\in P_k(X)$ for every $0\leq t<c.$
Since $\alpha+\eta\omega_H$ is big and $\sigma_V(\alpha+\eta\omega_H)=0$, there exists an effective real $k$-cycle $Z$ satisfying $[Z]=\alpha+\eta\omega_H$ and $a:=\mathrm{mult}_V(Z)<c$.
    
Write $Z=aV+W,$ where $W$ is effective and $V$ is not a component of $W$. Thus $[W]=\alpha+\eta\omega_H-a[V].$
Since $V$ and every irreducible component of $W$ have dimension $k$, the condition that $V$ is not a component of $W$ implies that $V\nsubseteq\mathrm{Supp}(W).$
Choose $x\in V\setminus\mathrm{Supp}(W).$
By the choice of $a$, we have $\eta\omega_H+a[V]\in P_k(X).$
By \cite[Lemma 7.2]{Lopez22}(Remark \ref{NSA}), $P_k(X)\subseteq \mathrm{NSA}_k(X),$
and hence, $\mathbf B_{\mathrm{num}}(\eta\omega_H+a[V])=\varnothing.$
In particular, there exists an effective $\mathbb R$-cycle $T$ such that $[T]=\eta\omega_H+a[V]$ and $x\notin\mathrm{Supp}(T).$ 
The cycle $W+T$ is effective, and
$$[W+T]=\alpha+\eta\omega_H-a[V] +\eta\omega_H+a[V] = \alpha+2\eta\omega_H= \alpha+\delta \omega_H.$$

Moreover, $x\notin\mathrm{Supp}(W+T).$
Thus $x\notin \mathbf B_{\mathrm{num}} (\alpha+\delta \omega_H),$ contradicting $V\subseteq \mathbf B_{\mathrm{num}} (\alpha+\delta \omega_H).$
Therefore $\sigma_V(\alpha)>0.$ This proves $\mathbf B_-^{[k]}(\alpha)\subseteq \mathrm{Supp}N_\sigma(\alpha),$ and the proof is complete.
\end{proof}

The following is the immediate consequence of Theorem \ref{thm6}.

\begin{corollary}
Let $\alpha\in\overline{\mathrm{Eff}}_k(X).$ Then $\mathbf B_-(\alpha)$ contains only finitely many irreducible $k$-dimensional subvarieties.
\end{corollary}
As an application, the following result gives an answer to the question posed by Lopez in \cite[Remark~7.6]{Lopez22} concerning the relation between restricted base loci and negative parts of $\sigma$-decompositions. 
\begin{theorem}\label{thm6last}
For every $\alpha\in \overline{\mathrm{Eff}}_k(X)$, we have 
$\mathbf B_-(\alpha)=\mathbf B_-(P_\sigma(\alpha))\cup \mathrm{Supp}N_\sigma(\alpha).$
\end{theorem}
\begin{proof} 
Fix an ample divisor $H$ on X and let $\omega_H=[H^{n-k}]\in N_k(X)$. Let $\displaystyle \Delta=\sum_{\dim V=k}\sigma_V(\alpha)V \in Z_k(X)_\mathbb R$ be the real effective $k$-cycle such that $N_\sigma(\alpha)=[\Delta]$, and let $P= P_\sigma(\alpha)=\alpha - [\Delta].$ We first recall from \cite[Proposition 4.1(vi)]{Lopez22} that we have 
$\displaystyle \mathbf B_-(\alpha)=  \bigcup_{\delta >0} \mathbf B_{\mathrm{num}} \left( \alpha+\delta \omega_H \right).$
For every $\delta>0,$ and $Z\in |P+\delta\omega_H|_{\mathrm{num}}$, since $Z+\Delta\in|\alpha+\delta\omega_H|_{\mathrm{num}},$ we have
$$\mathbf B_{\mathrm{num}} \left( \alpha+\delta \omega_H \right)\subseteq \mathbf B_{\mathrm{num}} \left( P+\delta\omega_H \right)\cup \mathrm{Supp}\Delta.$$
Taking union over $\delta>0,$ we obtain $\mathbf B_-(\alpha)\subseteq \mathbf B_-(P)\cup \mathrm{Supp}\Delta$.
\vskip0.1in
For the converse inclusion, Theorem \ref{thm6} gives $\mathrm{Supp}\Delta\subseteq \mathbf B_-(\alpha).$ Therefore, it remains to prove $\mathbf B_-(P)\subseteq \mathbf B_-(\alpha)$.
Let $x\notin \mathbf B_-(\alpha)$, and fix $\delta>0.$ For any $\epsilon>0,$ we let $\Delta_\epsilon= \textstyle \sum\nolimits_{\dim V=k}\sigma_V(\alpha+\epsilon\omega_H)V$.
Since $\sigma_V(\omega_H)=0,$ subadditivity gives $0\leq \sigma_V(\alpha+\epsilon\omega_H)\leq \sigma_V(\alpha),$ for every $k$-dimensional subvariety $V$. Thus $0\leq\Delta_\epsilon \leq \Delta,$ coefficientwise. Moreover, Lemma~\ref{continuity}-(b) gives $\displaystyle \lim_{\epsilon\to 0^+}\sigma_V (\alpha+\epsilon\omega_H)=\sigma_V(\alpha).$
Since $\Delta$ has finite support, it follows that $[\Delta-\Delta_\epsilon] \rightarrow 0$ as $\epsilon\to 0^+$ in $N_k(X)$. 

Consider the class
$\eta_\varepsilon = (\delta-\varepsilon)\omega_H -[\Delta-\Delta_\varepsilon],$
then $\eta_\epsilon\to \delta \omega_H$ as $\epsilon\to 0^+.$ 
Since $\delta H$ is ample and $\mathbf{B}_{\mathrm{num}}(0)=\varnothing$, we have
$\delta\omega_H=[(\delta H)\cdot H^{n-k-1}] \in P_k(X).$
Since $X$ is smooth, we have
$P_k(X)=\mathrm{Int}(\mathrm{NSA}_k(X))$ by \cite[Lemma~7.2]{Lopez22}(Remark \ref{NSA}). 
It follows that $\eta_\epsilon\in P_k(X)$ for all sufficiently small $\epsilon>0$. In particular,
$\mathbf{B}_{\mathrm{num}}(\eta_\epsilon)=\varnothing.$
Choose such an $\epsilon$ with $0<\epsilon<\delta$. There is an effective real $k$-cycle $T_\epsilon\in |\eta_\epsilon|_\mathrm{num}$ whose support does not contain $x$. Since $x\notin \mathbf{B}_-(\alpha)$, we also have $x\notin \mathbf{B}_\mathrm{num}(\alpha+\epsilon \omega_H)$. Thus, there exists $Z_\epsilon\in |\alpha+\epsilon \omega_H|_{\mathrm{num}}$ such that $x\notin \mathrm{Supp}Z_\epsilon$. 
By Lemma \ref{lemS4}, $\Delta_\epsilon\leq Z_\epsilon$ coefficientwise. Consequently, $Z_\epsilon-\Delta_\epsilon+T_\epsilon$ is an effective real $k$-cycle whose support does not contain $x$. Moreover, 
$$[Z_\epsilon-\Delta_\epsilon+T_\epsilon]=\alpha+\epsilon \omega_H-[\Delta_\epsilon]+ (\delta-\varepsilon)\omega_H -[\Delta-\Delta_\varepsilon]=\alpha-[\Delta]+\delta \omega_H=P+\delta \omega_H.$$
Therefore, $x\notin \mathbf{B}_\mathrm{num}(P+\delta \omega_H).$ Since $\delta>0$ was arbitrary, we conclude that $x\notin \mathbf B_-(P)$. Hence $\mathbf{B}_-(P)\subseteq \mathbf{B}_-(\alpha)$. 
\vskip 0.1in
This completes the proof.
\end{proof}

\bigskip

\noindent
\textsc{Department of Mathematics, Yonsei University, 50 Yonsei-ro, Seodaemun-gu, Seoul
03722, Republic of Korea}
\vskip 0.1in
\noindent
\textit{Email address:} eithu.k@yonsei.ac.kr
\end{document}